\documentclass[11pt,letterpaper,reqno]{amsart}
\usepackage[marginratio=1:1]{geometry}

\usepackage{amssymb,latexsym, amsmath, amsxtra, mathrsfs, bm}

\usepackage{graphicx}
\usepackage{xcolor}
\usepackage{subcaption}

\usepackage{verbatim}
\usepackage[abs]{overpic}
\usepackage{hyperref}
\usepackage{mathtools}

\DeclareMathAlphabet{\mathbbold}{U}{bbold}{m}{n}

\allowdisplaybreaks[3]
\theoremstyle{plain}
        \newtheorem{theorem}{Theorem}[section]
        \newtheorem*{theorem*}{Theorem}
        \newtheorem*{conj*}{Conjecture}
        \newtheorem{lemma}[theorem]{Lemma}
        \newtheorem{proposition}[theorem]{Proposition}

\theoremstyle{definition}
        
        \newtheorem{rem}[theorem]{Remark}

\theoremstyle{remark}

\numberwithin{equation}{section}
\numberwithin{theorem}{section}
\numberwithin{table}{section}
\numberwithin{figure}{section}

\renewcommand{\le}{\leqslant}

\renewcommand{\ge}{\geqslant}

\newcommand{\diam}  {\operatorname{diam}}

\newcommand{\inter}  {\operatorname{int}}

\newcommand{\id} {\operatorname{id}}

\newcommand{\RE} {\operatorname{Re}}
\newcommand{\card} {\operatorname{card}}
\newcommand{\supp}{\operatorname{supp}}

\newcommand{\ve}{\varepsilon}
\newcommand{\R}{\mathbb{R}}

\newcommand{\C}{\mathbb{C}}

\newcommand{\Q}{\mathbb{Q}}
\newcommand{\N}{\mathbb{N}}
\newcommand{\Z}{\mathbb{Z}}

\newcommand{\CDach}{\widehat{\mathbb{C}}}

\providecommand{\abs}[1]{\lvert#1\rvert}
\providecommand{\Absbig}[1]{\bigl\lvert#1\bigr\rvert}

\providecommand{\Absbigg}[1]{\biggl\lvert#1\biggr\rvert}

\providecommand{\norm}[1]{\lVert#1\rVert}

\newcommand{\I}{\mathfrak{i}}
\newcommand{\J}{\mathfrak{j}}

\newcommand{\Lip}{\operatorname{Lip}}

\newcommand{\CCC}{C}

\newcommand{\cA}{\mathcal{A}}

\newcommand{\cC}{\mathcal{C}}
\providecommand{\cD}{}
\renewcommand{\cD}{\mathcal{D}}

\newcommand{\cF}{\mathcal{F}}

\providecommand{\cH}{}
\renewcommand{\cH}{\mathcal{H}}

\newcommand{\cM}{\mathcal{M}}

\newcommand{\cP}{\mathcal{P}}

\newcommand{\cZ}{\mathcal{Z}}

\newcommand{\hJ}{\widehat{J}}

\newcommand{\hS}{\widehat{S}}

\newcommand{\hmu}{\widehat{\mu}}

\newcommand{\oV}{\overline{V}}
\newcommand{\oW}{\overline{W}}

\newcommand{\op}{\overline{p}}

\newcommand{\ow}{\overline{w}}

\newcommand{\oz}{\overline{z}}

\newcommand{\tf}{\widetilde{f}}

\renewcommand{\=}{\coloneqq}
\usepackage{enumitem}
\usepackage[noabbrev,capitalise]{cleveref}

\providecommand{\T}{\mathbb{T}}

\providecommand{\dd}{\mathrm{d}}

\title[Lyapunov maximizing measures for hyperbolic rational maps]{Lyapunov maximizing measures\break for hyperbolic rational maps}

\makeatletter
\renewcommand{\@setauthors}{%
  \begingroup
  \trivlist
  \centering\normalsize \@topsep30\p@\relax
  \advance\@topsep by -\baselineskip
  \item\relax
  \authors
  \vspace{14pt}
  \endtrivlist
  \endgroup
}
\makeatother

\author[Fabrizio~Bianchi, Junwen~Huang, Zhiqiang~Li, and Yiqing~Sun]{%
  \begin{tabular}{c}Fabrizio~Bianchi\\[-3pt]\Small University of Pisa  \end{tabular}\;
  \begin{tabular}{c}Junwen~Huang\\[-3pt]\Small Peking University  \end{tabular}\;
  \begin{tabular}{c}Zhiqiang~Li\\[-3pt]\Small Peking University  \end{tabular}\;
  \begin{tabular}{c}Yiqing~Sun\\[-3pt]\Small Peking University  \end{tabular}
}

\begin{document}

	

	\begin{abstract}
    Let $f$ be a hyperbolic rational map of degree $d\ge 2$ on the Riemann sphere. We prove that every Lyapunov maximizing measure on the Julia set of $f$ has zero entropy unless $f$ is M\"obius conjugate to $z\mapsto z^{\pm d}$. In the latter case, every invariant probability measure on the Julia set is Lyapunov maximizing.
	\end{abstract}
	
	\maketitle

\section{Introduction}

\subsection{Motivation and background}

Given a continuous self-map $T\colon X\to X$ of a compact metrizable space $X$, ergodic optimization concerns the $T$-invariant Borel probability measures that maximize or minimize the integral of a given continuous potential (see~\cite{Boc18,Je06,Je19} for surveys).
Numerical experiments of Hunt and Ott~\cite{HO96a,HO96b} suggested that, even for chaotic systems, a typical sufficiently regular potential has a maximizing measure supported on a periodic orbit.
Yuan and Hunt~\cite{YH99} formulated a topological version of this conjecture for uniformly hyperbolic systems.
Following a series of contributions~\cite{Bou01,Bou08,BQ07,CLT01,Mo08,QS12}, Contreras~\cite{Co16} proved that for an expanding map, every potential in an open and dense subset of the space of Lipschitz potentials has a unique maximizing measure supported on a periodic orbit.
Huang, Lian, Ma, Xu, and Zhang~\cite{HLMXZ25} established the same conclusion for a class of systems including Axiom~A attractors.
See also~\cite{LZ25} for expanding Thurston maps and~\cite{GSZ25} for potentials of higher regularity over real analytic expanding circle maps.

Every invariant measure supported on a periodic orbit has zero entropy.
Morris~\cite{Mo08} established the genericity of this weaker property for H\"older potentials over subshifts of finite type and for Lipschitz potentials over $C^2$ expanding circle maps.
For results on the entropy of maximizing measures of generic continuous potentials, see~\cite{Br08,Mo10,MSV20,STY26,YZ22}.

Beyond the generic setting, maximizing measures need not be supported on periodic orbits.
It is natural to ask whether they still have zero entropy.
Consider the doubling map $T(x)\=2x\pmod{1}$ on $\T\=\R/\Z$.
Confirming conjectures of Jenkinson~\cite{Je96,Je00}, Bousch~\cite{Bou00} proved that each nonconstant trigonometric polynomial of degree one has a unique maximizing measure.
For some of these potentials the maximizing measure is not supported on a periodic orbit, yet in every case it is Sturmian and hence has zero entropy (see also~\cite{Je07,Je08,Ga23}).

Jenkinson~\cite[Problem~3.12]{Je06} asked whether a measure of positive entropy could be the unique maximizing measure for a real analytic potential over the doubling map (see also~\cite[Section~1]{Boc18}).
In 2024, Gao and Shen~\cite{GS24} answered this question in the negative.
They proved that for a real analytic expanding circle map, every optimizing measure of a real analytic potential has zero entropy unless the potential is cohomologous to a constant.

In \emph{Lyapunov optimization}, the potential is determined by the map itself.
For a $C^1$ expanding circle map $T$, it is $\log\abs{T'}$.
Jenkinson and Morris~\cite{JM08} proved that a generic $C^1$ expanding circle map has a unique Lyapunov maximizing measure with full support and zero entropy.
For Lyapunov minimizing measures in dimension one, see~\cite{CLT01,HXY25,ST20}, and for the total Lyapunov exponent in higher dimensions, see~\cite{MT13}.
For real analytic expanding circle maps, Gao and Shen~\cite{GS24} proved that every Lyapunov optimizing measure has zero entropy unless the map is analytically conjugate to a linear map.

Motivated by this result of Gao and Shen, we study Lyapunov optimization in holomorphic dynamics.
We prove that for each hyperbolic rational map of degree $d\ge 2$, every Lyapunov maximizing measure has zero entropy unless the map is M\"obius conjugate to $z\mapsto z^{\pm d}$.

\subsection{Main result}

Let $\CDach\=\C\cup\{\infty\}$ denote the Riemann sphere.
Let $f\colon\CDach\to\CDach$ be a hyperbolic rational map of degree $d\ge2$ with Julia set $J(f)$.
Recall that $f$ is \emph{hyperbolic} if the closure of the union of the forward orbits of its critical points is disjoint from $J(f)$.
We write $f^\#$ for the spherical derivative of $f$, i.e. the norm of its derivative with respect to the spherical metric.
Since $f$ has no critical points on $J(f)$, the potential $\ell_f\=\log f^\#$ is continuous on $J(f)$.

Let $\cM(J(f),f)$ denote the set of $f$-invariant Borel probability measures on $J(f)$.
For each $\mu\in\cM(J(f),f)$, we write $\chi_\mu(f)\=\int_{J(f)}\ell_f\,\dd\mu$ for its average Lyapunov exponent and $h_\mu(f)$ for its measure-theoretic entropy.

For each continuous potential $\psi\colon J(f)\to\R$, write
\begin{equation*}
    Q(f,\psi)\=\sup\biggl\{\int_{J(f)}\psi\,\dd\nu:\nu\in\cM(J(f),f)\biggr\}.
\end{equation*}
The supremum is attained since $\cM(J(f),f)$ is nonempty and weak$^\ast$ compact.
In particular, $Q\=Q(f,\ell_f)$ is the largest average Lyapunov exponent.
We call $\mu\in\cM(J(f),f)$ \emph{Lyapunov maximizing}, or simply \emph{maximizing}, if $\chi_\mu(f)=Q$.

\begin{theorem}\label{thm:main}
Let $f\colon\CDach\to\CDach$ be a hyperbolic rational map of degree $d\ge2$.
Then exactly one of the following holds:
\begin{enumerate}[label=\rm{(\roman*)}]
    \smallskip
    \item\label{it:main-power}
    The map $f$ is M\"obius conjugate to $z\mapsto z^{\pm d}$, and every measure $\mu\in\cM(J(f),f)$ is Lyapunov maximizing.

    \smallskip
    \item\label{it:main-zero}
    The map $f$ is not M\"obius conjugate to $z\mapsto z^{\pm d}$, and every Lyapunov maximizing measure $\mu\in\cM(J(f),f)$ has zero entropy.
\end{enumerate}
\end{theorem}

From the perspective of holomorphic dynamics, the Lyapunov exponent also plays a central role in the dimension theory of Julia sets. Let $\mu_f$ denote the measure of maximal entropy of $f$. By the Mañé–Manning formula, its Hausdorff dimension satisfies $\dim_H\mu_f= \log d / \chi_{\mu_f}(f)$. Zdunik proved that, apart from the parabolic-orbifold cases, one has $\dim_H\mu_f<\dim_H J(f)$ \cite{Zd90}. She subsequently showed that $\chi_{\mu_f}(f)$ is strictly smaller than the supremum of the Lyapunov exponents of periodic orbits, outside an explicitly characterized exceptional family \cite{Zd14}. Combined with the Mañé–Manning formula, Theorem 1.1 complements these rigidity results by showing that, outside of this exceptional family, every ergodic Lyapunov maximizing measure has Hausdorff dimension zero.

\subsection{Strategy of the proof}

The strategy for proving Theorem~\ref{thm:main} is to construct a covariant complex-valued function via convex geometry and use it to compare backward orbits.
To carry out this comparison on Julia sets, we further develop the technique of Gao and Shen.
For real analytic expanding circle maps, their approach is to associate a real analytic auxiliary function to each backward orbit~\cite{GS24}.
At each point in the support of a maximizing measure, they compare these functions from the left and from the right.
For a real analytic potential not cohomologous to a constant, they show that there is at most one maximal backward orbit for each of these two comparisons~\cite[Lemma~3.1 and Proposition~3.2]{GS24}.
It follows from their main theorem that the restriction of the circle map to the support has zero topological entropy.

In complex dynamics, however, the Julia set need not be a quasicircle or even a Jordan curve.
Neither Gao and Shen's transversality theorem nor their one-sided comparison of auxiliary functions on the circle applies directly in our setting.
Since $f$ has no holomorphic inverse branch on the whole Riemann sphere, we construct the inverse branches and the corresponding holomorphic auxiliary functions locally in Sections~\ref{sec:branches} and~\ref{sec:symmetries}, respectively.
Using techniques from the theory of local symmetries of Julia sets~\cite[Corollary~2.4]{DFG23} (see also~\cite{Lev90,JX25}), we prove a rigidity result analogous to Gao and Shen's transversality theorem (Proposition~\ref{prop:separation}).

Suppose that there exists an ergodic Lyapunov maximizing measure $\mu$ of positive entropy.
For each $x\in\supp\mu$, consider the gradients at $x$ of the real parts of the auxiliary functions associated with backward orbits of $x$ in $\supp\mu$.
Using a semiconvex extension of a sub-action from $\supp\mu$ and the geometry of subdifferentials of convex functions, we show in Section~\ref{sec:geometry} that the convex hull of these gradients is a nondegenerate line segment for $\mu$-almost every $x$.
The normals to these segments define a covariant line field.
From this line field and the sub-action we construct a covariant complex-valued function $G$ defined $\mu$-almost everywhere.

Using methods from real analysis, we then prove that $G$ is H\"older continuous on compact sets of $\mu$-measure arbitrarily close to $1$ (Proposition~\ref{prop:G}).
Finally, in Section~\ref{sec:main-proof} we use this regularity and the relation between $G$ and the holomorphic auxiliary functions to compare different inverse branches.
This comparison, together with the measure estimates obtained from positive entropy in Section~\ref{sec:information}, yields a contradiction.

\subsection*{Acknowledgments}
F.~B.\ wants to thank Peking University for its hospitality during his visit in May 2025, when this collaboration was initiated. The authors want to thank Yixuan~Huang for numerous comments on an early version of the manuscript. J.~H., Z.~L., and Y.~S.\ were partially supported by Beijing Natural Science Foundation (JQ25001) and National Natural Science Foundation of China (12471083). F.~B.\ is affiliated to the GNSAGA group of INdAM and was supported by the ANR project TIGerS/ANR-24-CE40-3604 and by the MIUR Excellence Department Project CUP I57G22000700001.

\subsection*{AI Statement}
No artificial intelligence (AI) tools were used in the research, mathematical arguments, or proofs in this manuscript.

\section{Preliminaries}\label{sec:branches}

Throughout this article, we follow the convention that $\N \= \{1,\,2,\,\ldots\}$ and $\N_0 \= \N\cup\{0\}$.
For $z\in\C$ and $r>0$, we denote by $B(z,r)$ the open Euclidean disk of radius $r$ centered at $z$.

For an open disk $U\subseteq\C$, let $\cH(U)$ denote the space of holomorphic functions on $U$, equipped with the topology of locally uniform convergence.

Let $F$ be a holomorphic function on $U$, such that $F,\, F',\, F''$ are bounded on $U$. Define
\begin{equation*}
    \norm{F}_{\CCC^2(U)}\=\max\bigl\{\sup\bigl\{\Absbig{F^{(j)}(z)}:z\in U\bigr\}:j\in\{0,1,2\}\bigr\},
\end{equation*}
where $F^{(0)}\=F$.

\subsection{Hyperbolic rational maps and inverse branches}

We fix a hyperbolic rational map $f\colon\CDach\to\CDach$ of degree $d\ge2$ and write $J\=J(f)$.
The statement of Theorem~\ref{thm:main} is invariant under M\"obius conjugacy: for any M\"obius transformation $L$, set $\tf \= L\circ f\circ L^{-1}$; then $J\bigl(\tf\bigr)=L(J)$, and for all $z\in J$,
\begin{equation*}
    \ell_{\tf}(L(z))=\ell_f(z)+\log L^\#(f(z))-\log L^\#(z).
\end{equation*}
The coboundary $\log L^\#\circ f-\log L^\#$ is continuous on $J$ and has zero integral with respect to every $\mu\in\cM(J,f)$.
It follows that the bijection $L_*\colon\cM(J,f)\to\cM\bigl(J\bigl(\tf\bigr),\tf\bigr)$ preserves average Lyapunov exponents and maximizing measures; since $L$ topologically conjugates $(J,f)$ to $\bigl(J\bigl(\tf\bigr),\tf\bigr)$, $L_*$ also preserves entropy.

For the remainder of this section and throughout Sections~\ref{sec:information}--\ref{sec:geometry}, we assume that $f$ is not M\"obius conjugate to $z\mapsto z^{\pm d}$.
Since $f$ is hyperbolic, its Fatou set $\CDach\smallsetminus J$ is nonempty.
Replacing $f$ by a M\"obius conjugate if necessary, we may assume that $\infty\notin J$.
Then $J$ is a compact, completely invariant subset of $\C$, and $f$ is holomorphic with $f'\neq0$ on an open neighbourhood of $J$.
The function $\phi(z)\=\log\abs{f'(z)}$ is smooth on this neighbourhood; in particular, its restriction $\phi\colon J\to\R$ is Lipschitz.
By the formula for the spherical derivative,
\begin{equation}\label{eq:spherical-coboundary}
    \ell_f(z)=\phi(z)+\log\bigl(1+\abs{z}^2\bigr)-\log\bigl(1+\abs{f(z)}^2\bigr) \quad \text{ for all } z\in J.
\end{equation}
Since $z\mapsto\log\bigl(1+\abs{z}^2\bigr)$ is continuous on $J$, integrating~\eqref{eq:spherical-coboundary} with respect to any $\mu\in\cM(J,f)$ yields $\int_J\phi\,\dd\mu=\int_J\ell_f\,\dd\mu=\chi_\mu(f)$.
Consequently, $Q(f,\phi)=Q(f,\ell_f)=Q$, and a measure $\mu\in\cM(J,f)$ is Lyapunov maximizing if and only if $\int_J\phi\,\dd\mu=Q$.

Since $f$ is hyperbolic, it is uniformly expanding on $J$: there exist constants $A>0$ and $\lambda>1$ such that
\begin{equation}\label{eq:expansion}
    \abs{(f^n)'(x)}\ge A\lambda^n \quad \text{ for all } x\in J \quad \text{ and } \quad n\in\N,
\end{equation}
noting that the spherical and Euclidean metrics are uniformly equivalent on the compact set $J\subseteq\C$.
We recall the following standard estimates for inverse branches.

\begin{lemma}\label{lem:branches}
There exist a bounded open neighbourhood $V$ of $J$, on whose closure $f$ is holomorphic with $f'\ne0$, and constants $r_0>0$, $C>0$, and $0<\rho<1$ with the following properties.
For each $x\in J$, $n\in\N$, and $y\in f^{-n}(x)$, the inverse branch $g$ of $f^n$ sending $x$ to $y$ extends to a univalent holomorphic map $g\colon B(x,2r_0)\to V$ satisfying
\begin{equation}\label{eq:branch}
    \abs{g'(z)}\le C\rho^n \quad \text{ and } \quad \abs{g(z)-g(w)}\le C\rho^n\abs{z-w}
\end{equation}
for all $z,\,w\in B(x,2r_0)$.
Moreover, for each $k\in\N$ and $0<r<2r_0$, there exists a constant $C_{k,r}>0$, independent of $x$, $y$, and $n$, such that $\Absbig{g^{(k)}}\le C_{k,r}\rho^n$ on $B(x,r)$.
\end{lemma}
\begin{proof}
Fix a bounded open neighbourhood $V$ of $J$ such that $f$ is holomorphic and $f'\ne0$ on $\oV$.
By~\cite[Theorem~19.1]{Mil06}, there exist an open neighbourhood $W$ of $J$ with $\oW\subsetneq V$ and $f^{-1}(W)\subseteq W$, a smooth conformal metric on a neighbourhood of $\oW$, and a constant $\kappa>1$ such that $f$ expands tangent vectors by a factor of at least $\kappa$ on $f^{-1}(W)$ in this metric.
Choose $r_0>0$ small enough that $B(x,2r_0)\subseteq W$ for every $x\in J$.
Since $f\colon\CDach\to\CDach$ is proper and $f'\ne0$ on $f^{-1}(W)\subsetneq V$, the map $f^n\colon f^{-n}(W)\to W$ is an unbranched covering for every $n\in\N$.
As $B(x,2r_0)$ is simply connected, for each $x\in J$, $n\in\N$, and $y\in f^{-n}(x)$, the inverse branch of $f^n$ sending $x$ to $y$ extends to a univalent holomorphic map $g\colon B(x,2r_0)\to f^{-n}(W)\subseteq W\subsetneq V$.

In the expanding conformal metric, $g$ contracts tangent vectors by a factor of at most $\kappa^{-n}$.
On the compact set $\oW$, the conformal and Euclidean metrics are uniformly comparable.
Thus the first inequality in~\eqref{eq:branch} holds with $\rho \= \kappa^{-1}$.
Integrating the bound for $\abs{g'}$ along the Euclidean segment joining $z$ and $w$ in $B(x,2r_0)$ gives the second inequality in~\eqref{eq:branch}.
Fix $k\in \N$ and $0<r<2r_0$.
Cauchy's estimates for $g'$ on $B(x,2r_0)$ give $\Absbig{g^{(k)}}\le C_{k,r}\rho^n$ on $B(x,r)$.
Here $C_{k,r}$ is independent of $x$, $y$, and $n$.
\end{proof}

\subsection{Natural extensions and conditional measures}

The inverse limit of $f|_J$ is the compact metric space
\begin{equation*}
    \hJ\=\bigl\{(x_0,x_{-1},\ldots)\in J^{\{0,\,-1,\,-2,\,\dots\}}: f(x_{-n})=x_{-n+1} \quad \text{ for all } n\in\N\bigr\}
\end{equation*}
equipped with product topology.
An element $\widehat{x}=(x_0,x_{-1},x_{-2},\dots)\in\hJ$ is called a \emph{backward orbit} of $x_0$.
We define the natural projection $\pi_0\colon\hJ\to J$ and the homeomorphism $\widehat f\colon\hJ\to\hJ$ by
\begin{equation*}
    \pi_0(\widehat{x})\=x_0 \quad \text{ and } \quad \widehat f(\widehat x) \= (f(x_0),x_0,x_{-1},\ldots),
\end{equation*}
and write $\sigma\=\widehat f^{-1}$ for the inverse homeomorphism.
The pair $\bigl(\hJ,\widehat{f}\bigr)$ is the natural extension of $(J,f)$ (see~\cite[Section~10.4]{CFS82} and~\cite[Section~2.7]{PU10}).
For $k\in\Z$, write $x_k\=\pi_0\bigl(\widehat{f}^{\,k}(\widehat{x})\bigr)$.
Each $\mu\in\cM(J,f)$ has a unique $\widehat{f}$-invariant lift $\hmu$ with $(\pi_0)_*\hmu=\mu$.
All coordinate marginals of $\hmu$ equal $\mu$, and $\hmu$ is ergodic if $\mu$ is ergodic.
By Rokhlin's disintegration theorem~\cite{Rok49} (see also~\cite[Theorem~5.1.11]{VO16}), we have
\begin{equation}\label{eq:disintegration}
    \hmu=\int_J \hmu_x\,\dd\mu(x),
\end{equation}
where for $\mu$-almost every $x\in J$, $\hmu_x$ is a Borel probability measure supported on the fiber $\pi_0^{-1}(\{x\})$.

Fix a disk $U \= B(z_0,r_0/4)$ centered at a point $z_0\in J$.
Let $\Sigma_U$ denote the space of compatible sequences of inverse branches $\I=(g_{\I,n})_{n\in\N_0}$ on $U$, where $g_{\I,0} \= \id_U$, each $g_{\I,n}\colon U\to\C$ is a holomorphic inverse branch of $f^n$, and $f\circ g_{\I,n+1}=g_{\I,n}$ on $U$ for all $n\in\N_0$.
Give $\Sigma_U$ the topology induced by the product of the finite discrete sets of inverse branches of $f^n$ on $U$.
For $\I\in\Sigma_U$ and $x\in U\cap J$, write
\begin{equation*}
    \I(x)\=(x,g_{\I,1}(x),g_{\I,2}(x),\ldots)\in\hJ
\end{equation*}
for the backward orbit of $x$ determined by $\I$.
The map $(\I,x)\mapsto\I(x)$ is continuous.
By Lemma~\ref{lem:branches}, every backward orbit of a point $x\in U\cap J$ extends uniquely to a compatible sequence of inverse branches on $U$.
Thus for each $x\in U\cap J$, the map $\I\mapsto\I(x)$ is a continuous bijection from $\Sigma_U$ onto $\pi_0^{-1}(\{x\})$, hence a homeomorphism by compactness.
Likewise, for every compact set $K\subseteq U\cap J$, the map $(\I,x)\mapsto\I(x)$ restricts to a homeomorphism from $\Sigma_U\times K$ onto $\pi_0^{-1}(K)$.
Using a countable compact exhaustion of $U\cap J$, we can obtain a Borel isomorphism from $\Sigma_U\times(U\cap J)$ onto $\pi_0^{-1}(U\cap J)$.
For $\mu$-almost every $x\in U\cap J$, let $\hmu_x^U$ be the unique Borel probability measure on $\Sigma_U$ given by
\begin{equation*}
    (\I\mapsto\I(x))_*\hmu_x^U=\hmu_x.
\end{equation*}
The family $\bigl(\hmu_x^U\bigr)_{x\in U\cap J}$ defines a Borel probability kernel; we fix a version of it for the rest of this article.

\subsection{Local symmetries of Julia sets}

A rational map of degree $d\ge2$ is called \emph{exceptional} if it is M\"obius conjugate to a power map $z\mapsto z^{\pm d}$, a signed Chebyshev polynomial, or a Latt\`es map.
Since signed Chebyshev polynomials and Latt\`es maps have critical points in their Julia sets, our standing assumptions imply that $f$ is nonexceptional.
Let $\mu_f$ denote the unique measure of maximal entropy of $f$~\cite{FLM83,Ly83,Ma83} (see also~\cite[Theorem~16.1]{Br65} for its construction in the polynomial case).

We shall consider local symmetries of $J$ that preserve $\mu_f$.
For an open disk $D\subseteq\C$ intersecting $J$, let $T\colon D\to\C$ be a univalent holomorphic map.
We say that $T$ \emph{preserves $J$ locally} if
\begin{equation*}
    T^{-1}(J)\cap D=J\cap D.
\end{equation*}
The pullback measure $T^*\mu_f$ on $D$ is defined by $(T^*\mu_f)(E)\=\mu_f(T(E))$ for each Borel set $E\subseteq D$.

\begin{lemma}\label{lem:symmetry-finite}
Suppose that $f$ is nonexceptional, and let $D\subseteq\C$ be an open disk intersecting $J$.
Then there are only finitely many univalent holomorphic maps $T\colon D\to\C$ that preserve $J$ locally and satisfy $T^*\mu_f=\mu_f$ on $D$.
\end{lemma}

\begin{proof}
Since $f$ is nonintegrable in the terminology of Dujardin, Favre, and Gauthier, the conclusion follows from~\cite[Corollary~2.4]{DFG23} with comparison constant~$1$.
\end{proof}

\section{Backward Orbits and Measure-Theoretic Estimates}\label{sec:information}

Let $\mu\in\cM(J,f)$ be an ergodic measure with $h\=h_\mu(f)>0$.

\subsection{Coding of backward orbits}

For a finite Borel partition $\cP\=\{P_1,\,P_2,\,\ldots,\,P_\ell\}$ of $J$ and $k\in\Z$, let $X_k(\widehat x)$ be the unique index $j$ such that $x_k\in P_j$.
For each $\widehat{x}\in\hJ$ and each $n\in\N$, define the word
\begin{equation*}
    w_n(\widehat{x})\=(X_{-1}(\widehat{x}),X_{-2}(\widehat{x}),\ldots,X_{-n}(\widehat{x}))\in\{1,\,2,\,\ldots,\,\ell\}^n.
\end{equation*}
For $u\in\{1,\,2,\,\ldots,\,\ell\}^n$ and $x\in J$, define
\begin{equation*}
    p_u(x)\=\hmu_x\bigl(\bigl\{\widehat x\in\pi_0^{-1}(\{x\}):w_n(\widehat x)=u\bigr\}\bigr).
\end{equation*}
For $U\=B(z_0,r_0/4)$ with $z_0\in J$ and $x\in U\cap J$, set
\begin{equation*}
    [u]_x\=\{\I\in\Sigma_U:w_n(\I(x))=u\}.
\end{equation*}
Fix $\ve>0$. For each $n\in\N$, define
\begin{align*}
    W_n(\ve)&\=\bigl\{u\in\{1,\,2,\,\ldots,\,\ell\}^n:\hmu(\{w_n=u\})\ge e^{-(h+\ve)n}\bigr\},\\
    \cA_n(\ve)&\=\bigl\{\widehat{x}\in\hJ:w_n(\widehat{x})\in W_n(\ve),\, p_{w_n(\widehat{x})}(\pi_0(\widehat{x}))\le e^{-(h-\ve)n}\bigr\}.
\end{align*}
For simplicity, we write $W_n$ and $\cA_n$ for $W_n(\ve)$ and $\cA_n(\ve)$. For a Borel set $E\subseteq J$, write $\mu|_E(A)\=\mu(A\cap E)$ for every Borel set $A\subseteq\C$.

\begin{proposition}\label{prop:information}
There exists a finite Borel generating partition $\cP\=\{P_1,\,P_2,\,\ldots,\,P_\ell\}$ of $J$ such that $f$ is injective on each atom and the following hold:
\begin{enumerate}[label=\rm{(\roman*)}]
    \smallskip
    \item\label{it:information-branches}
    The radius $r_0$ in Lemma~\ref{lem:branches} can be chosen to have the following property.
    For $z_0\in J$, set $U\=B(z_0,r_0/4)$.
    Let $x,\,y\in U\cap J$, $\I,\,\J\in\Sigma_U$, and $n\in\N$.
    If $w_n(\I(x))=w_n(\J(y))$, then $g_{\I,k}=g_{\J,k}$ on $U$ for all $1\le k\le n$.

    \smallskip
    \item\label{it:information-words}
    For each $\ve>0$, we have
    \begin{equation*}
        \lim_{n\to+\infty}\hmu(\cA_n)=1 \quad \text{ and } \quad \card W_n\le e^{(h+\ve)n} \quad \text{ for all } n\in\N.
    \end{equation*}

    \smallskip
    \item\label{it:information-frostman}
    There exists $s>0$, depending only on $f$ and $\mu$, such that for each $\delta>0$ there exist a compact set $E\subseteq J$ with $\mu(E)>1-\delta$ and a constant $C_E>0$ satisfying
    \begin{equation}\label{eq:frostman}
        \mu|_E(B(z,r))\le C_Er^s \quad \text{ for all } z\in\C \quad \text{ and } \quad r>0.
    \end{equation}
\end{enumerate}
\end{proposition}

\begin{proof}
There exists an integer $n$ such that $f^n$ is a distance expanding map with respect to the Euclidean metric, thus $f|_J$ is positively expansive. Let $\delta_0>0$ be an expansivity constant and choose a finite Borel partition $\cP$ of $J$ whose atoms have diameter less than $\delta_0/2$.
By~\cite[Proposition~9.2.16]{VO16}, the maximum diameter of the atoms of $\bigvee_{j=0}^{n-1}f^{-j}\cP$ tends to zero as $n\to+\infty$.
Hence $\cP$ generates the Borel $\sigma$-algebra of $J$.
Since distinct points on $J$ with the same image are at least $\delta_0$ apart, $f$ is injective on each atom of $\cP$.

To prove~\ref{it:information-branches}, decrease $r_0$ so that $Cr_0<\delta_0$, where $C$ is the constant in~\eqref{eq:branch}.
Fix $U\=B(z_0,r_0/4)$ with $z_0\in J$. Suppose that $x,\,y\in U\cap J$, $\I\in[u]_x$, and $\J\in[u]_y$ for a word $u=(u_1,u_2,\ldots,u_n)$.
Fix $1\le k\le n$.
For each $0\le j<k$, since $g_{\I,k-j}(x)$ and $g_{\J,k-j}(y)$ belong to the same atom $P_{u_{k-j}}$, we have by~\eqref{eq:branch}
\begin{equation*}
    \begin{aligned}
        \Absbig{f^j(g_{\I,k}(x))-f^j(g_{\J,k}(x))}
        &=\abs{g_{\I,k-j}(x)-g_{\J,k-j}(x)}\\
        &\le\diam P_{u_{k-j}}+C\rho^{k-j}\abs{x-y}<\delta_0.
    \end{aligned}
\end{equation*}
For $j\ge k$, both images equal $f^{j-k}(x)$.
By positive expansiveness, $g_{\I,k}(x)=g_{\J,k}(x)$.
Since an inverse branch of $f^k$ is uniquely determined by its value at $x$, we obtain $g_{\I,k}=g_{\J,k}$ on $U$.

For~\ref{it:information-words}, note that $p_{X_{-1}(\widehat{x})}(x_0)>0$ for $\hmu$-almost every $\widehat{x}\in\hJ$.
For such $\widehat{x}$, define $I(\widehat{x})\=-\log p_{X_{-1}(\widehat{x})}(x_0)$.
The forward labels $X_0,\,X_1,\,\ldots$ generate the same $\sigma$-algebra as $x_0$, since $\cP$ is generating.
Thus $p_j(x_0)$ is the conditional probability of $X_{-1}=j$ given the forward labels sequence.
By ~\cite[Lemma~9.1.12 and Corollary~9.2.5]{VO16}, we have $\int_{\hJ} I\,\dd\hmu=h$.
For each $k\in\N$, the point $x_{-k}$ determines $x_0$ and $w_k(\widehat{x})$.
Conversely, because $f$ is injective on each atom of $\cP$, we can recover $x_{-1},\,x_{-2},\,\ldots,\,x_{-k}$ from $x_0$ and $w_k(\widehat{x})$.
Thus, by the invariance of $\hmu$, for $\hmu$-almost every $\widehat{x}\in\hJ$, each $k\in\N$, and each $j\in\{1,\,2,\,\ldots,\,\ell\}$, we have
\begin{equation*}
    \hmu(X_{-k-1}=j\mid x_0,w_k)=\hmu(X_{-k-1}=j\mid x_{-k})=p_j(x_{-k}).
\end{equation*}
By the chain rule for conditional probabilities,
\begin{equation*}
    p_{w_n(\widehat{x})}(x_0)=\prod_{k=0}^{n-1}p_{X_{-k-1}(\widehat{x})}(x_{-k}).
\end{equation*}
Applying Birkhoff's ergodic theorem to $\sigma=\widehat{f}^{-1}$, we obtain
\begin{equation*}
    -\frac{1}{n}\log p_{w_n(\widehat{x})}(x_0)=\frac{1}{n}\sum_{k=0}^{n-1}I\bigl(\sigma^k(\widehat{x})\bigr)\longrightarrow h
\end{equation*}
for $\hmu$-almost every $\widehat{x}\in\hJ$ as $n\to+\infty$.

The word cylinders are disjoint, and each word in $W_n$ has cylinder measure at least $e^{-(h+\ve)n}$. Hence $\card W_n\le e^{(h+\ve)n}$.
Under $\hmu$, the point $x_{-n}$ has distribution $\mu$ and its first $n$ forward labels are the entries of $w_n(\widehat{x})$ in reverse order.
Applying the Shannon--McMillan--Breiman theorem~\cite[Theorem~9.3.1]{VO16} to $(J,f,\mu)$ and $\cP$, we obtain $\hmu(\{w_n\in W_n\})\to1$.
Since $-n^{-1}\log p_{w_n(\widehat{x})}(x_0)\to h$ for $\hmu$-almost every $\widehat{x}\in\hJ$, it follows that $\hmu(\cA_n)\to1$.

Assertion~\ref{it:information-frostman} is a standard consequence of Ma\~n\'e's dimension formula.
By~\eqref{eq:spherical-coboundary} and~\eqref{eq:expansion}, we have $\chi_\mu(f)=\int_J\phi\,\dd\mu>0$.
Set $s\=h/(2\chi_\mu(f))$.
By~\cite[Theorem~A]{Ma88} (see also~\cite[Section~11.4]{PU10}), for $\mu$-almost every $x\in J$ we have
\begin{equation*}
    \lim_{r\downarrow0}\frac{\log\mu(B(x,r))}{\log r}=\frac{h}{\chi_\mu(f)}=2s.
\end{equation*}
For each $m\in\N$, define
\begin{equation*}
    E_m\=\bigl\{x\in J:\mu(B(x,t))\le m t^s \quad \text{ for all } t>0\bigr\}.
\end{equation*}
Each $E_m$ is compact because $x\mapsto\mu(B(x,t))$ is lower semicontinuous for each $t>0$ and $J$ is compact.
For $\mu$-almost every $x\in J$, the dimension formula gives $\mu(B(x,t))\le t^s$ for all sufficiently small $t>0$.
Since $\mu(B(x,t))\le1$ for all $t>0$, $\mu(B(x,t))/t^s$ is bounded over all $t>0$ for each such $x$.
Thus these points belong to $\bigcup_{m=1}^{+\infty}E_m$, and $\mu(E_m)\uparrow1$ since the sets $E_m$ are increasing.
Given $\delta>0$, choose $m\in\N$ with $\mu(E_m)>1-\delta$ and set $E\=E_m$.
If $B(z,r)\cap E\ne\emptyset$, choose $x\in B(z,r)\cap E$.
Then $B(z,r)\subsetneq B(x,2r)$, so $\mu|_E(B(z,r))\le\mu(B(x,2r))\le m(2r)^s$.
If $B(z,r)\cap E=\emptyset$, then $\mu|_E(B(z,r))=0$.
This proves~\eqref{eq:frostman} with $C_E\=2^s m$.
\end{proof}

\subsection{Sublevel set estimates}

We now combine a bound of the form~\eqref{eq:frostman} with the Cartan--Boutroux lemma~\cite[Theorem~III]{Car28} to obtain a uniform sublevel set estimate for a compact family of holomorphic functions.
For a related estimate for plurisubharmonic functions, see~\cite[Corollary~4.2]{Zer04}.

\begin{lemma}\label{lem:sublevel}
Let $B\subseteq U$ be compact, and let $\cF$ be a compact subset of $\cH(U)$ with $0\notin\cF$.
There exist $M\in\N$ and $\eta_0>0$ with the following property.
Let $\nu$ be a finite Borel measure on $\C$, and let $s,\,C_\nu>0$ satisfy $\nu(B(z,r))\le C_\nu r^s$ for all $z\in\C$ and $r>0$.
Then there exists $C'>0$ such that for each $F\in\cF$ and each $0<\eta<\eta_0$,
\begin{equation}\label{eq:sublevel}
    \nu(\{z\in B:\abs{F(z)}\le\eta\})\le C'\eta^{s/M}.
\end{equation}
\end{lemma}

\begin{proof}
For each $F_0\in\cF$, choose a disk $V$ such that $B\subseteq V$, $\oV\subsetneq U$, and $F_0\ne0$ on $\partial V$.
For all $F$ in a sufficiently small neighbourhood of $F_0$, $\abs{F}$ is uniformly bounded away from zero on $\partial V$. By Rouch\'e's theorem, the number $m$ of zeros of $F$ in $V$ (counted with multiplicity) is constant.
For each such $F$, let $P$ be the monic polynomial whose zeros are precisely those of $F$ in $V$, with the same multiplicities.
$P/F$ can be extended to a holomorphic function on $V$ that is uniformly bounded on $\partial V$, since $\abs{P}\le(\diam V)^m$; the maximum modulus principle therefore gives $\abs{F}\ge\eta_0\abs{P}$ on $B$ for some $\eta_0>0$ independent of $F$ in this neighbourhood.
By compactness of $\cF$, we may choose a uniform constant $\eta_0>0$ for all $F\in\cF$ and bound the degree $m$ of $P$ by a fixed $M\in\N$.

Now fix $F\in\cF$ and $0<\eta<\eta_0$.
If $m=0$, then $P\equiv1$, so $\abs{F}\ge\eta_0>\eta$ on $B$ and the sublevel set in~\eqref{eq:sublevel} is empty.
Otherwise, this sublevel set is contained in $\{z\in\C:\abs{P(z)}\le\eta/\eta_0\}$, which by the Cartan--Boutroux lemma can be covered by at most $m$ disks of total radius not exceeding $2e(\eta/\eta_0)^{1/m}\le 2e(\eta/\eta_0)^{1/M}$.
Applying the bound on $\nu$ to each disk and summing yields~\eqref{eq:sublevel} with $C'\=M C_\nu(2e)^s\eta_0^{-s/M}$.
\end{proof}

\subsection{Estimates for pairs of backward orbits}

For $U\=B(z_0,r_0/4)$ with $z_0\in J$, define the finite Borel measure $\Lambda_U$ on $\Sigma_U\times\Sigma_U\times(U\cap J)$ by
\begin{equation}\label{eq:pair-measure}
    \Lambda_U(A)\=\int_{U\cap J}\bigl(\hmu_x^U\otimes\hmu_x^U\bigr) (\{(\I,\J):(\I,\J,x)\in A\})\,\dd\mu(x)
\end{equation}
for every Borel set $A\subseteq\Sigma_U\times\Sigma_U\times(U\cap J)$.
We combine Proposition~\ref{prop:information} and Lemma~\ref{lem:sublevel} to estimate $\Lambda_U$ on sets of pairs of backward orbits with a common initial point.

\begin{lemma}\label{lem:pair-estimate}
Let $\cP$ and $U$ be as in Proposition~\ref{prop:information}~\ref{it:information-branches}.
Let $B\subseteq U\cap J$ be compact, let $\cF\subseteq\cH(U)$ be compact with $0\notin\cF$, and let $M$ be the integer given by Lemma~\ref{lem:sublevel}.
Suppose that $E\subseteq J$ is Borel and $\mu|_E$ satisfies~\eqref{eq:frostman} with exponent $s>0$.
Fix $\ve>0$, $C_0>0$, and $0<\theta<1$, and for each $n\in\N$, let $\cD_n\subseteq\Sigma_U^2\times(B\cap E)$ be a Borel set.
Assume that whenever a word pair $(u,w)$ occurs as $(w_n(\I(x)),w_n(\J(x)))$ for some $(\I,\J,x)\in\cD_n$, there is a function $F_{u,w}\in\cF$ such that every $(\I,\J,x)\in\cD_n$ realizing $(u,w)$ satisfies
\begin{equation*}
    \I(x),\,\J(x)\in\cA_n \quad \text{ and } \quad \abs{F_{u,w}(x)}\le C_0\theta^n.
\end{equation*}
Then there exists a constant $C>0$ such that
\begin{equation*}
    \Lambda_U(\cD_n)\le C e^{4\ve n}\theta^{sn/M}
\end{equation*}
for all sufficiently large $n\in\N$.
\end{lemma}

\begin{proof}
Let $\eta_0>0$ and $C'>0$ be given by Lemma~\ref{lem:sublevel} for $B$, $\cF$, and $\nu\=\mu|_E$.
Fix $n\in\N$ such that $C_0\theta^n<\eta_0$.
For each $(u,w)\in W_n\times W_n$, set
\begin{equation*}
    \cD_n(u,w)\=\{(\I,\J,x)\in\cD_n:(\I,\J)\in[u]_x\times[w]_x\}.
\end{equation*}
Since $\I(x),\,\J(x)\in\cA_n$ for each $(\I,\J,x)\in\cD_n$, $\cD_n$ is the disjoint union of the Borel sets $\cD_n(u,w)$.

Fix $(u,w)\in W_n\times W_n$ with $\cD_n(u,w)\ne\emptyset$ and choose $F_{u,w}\in\cF$ as in the hypothesis.
For each $(\I,\J,x)\in\cD_n(u,w)$, the hypothesis and the definition of $\cA_n$ give
\begin{equation*}
    \abs{F_{u,w}(x)}\le C_0\theta^n \quad \text{ and } \quad p_u(x),\,p_w(x)\le e^{-(h-\ve)n}.
\end{equation*}
By the definition of $\hmu_x^U$, for $\mu$-almost every $x\in B\cap E$ we have
\begin{equation*}
    \bigl(\hmu_x^U\otimes\hmu_x^U\bigr)([u]_x\times[w]_x)=p_u(x)p_w(x).
\end{equation*}
Thus, by~\eqref{eq:pair-measure} and Lemma~\ref{lem:sublevel},
\begin{align*}
    \Lambda_U(\cD_n(u,w)) &\le e^{-2(h-\ve)n}\mu|_E(\{x\in B:\abs{F_{u,w}(x)}\le C_0\theta^n\})\\
    &\le e^{-2(h-\ve)n}C'(C_0\theta^n)^{s/M}.
\end{align*}
Summing over $(u,w)\in W_n\times W_n$ and using Proposition~\ref{prop:information}~\ref{it:information-words}, we obtain
\begin{equation*}
    \Lambda_U(\cD_n)\le(\card W_n)^2 e^{-2(h-\ve)n}C'(C_0\theta^n)^{s/M}\le C'C_0^{s/M}e^{4\ve n}\theta^{sn/M}.\qedhere
\end{equation*}
\end{proof}

\section{Auxiliary Functions and Local Symmetries}\label{sec:symmetries}

\subsection{Holomorphic functions along backward orbits}

A continuous function $v\colon J\to\R$ is called a \emph{sub-action} for $\phi$ if
\begin{equation}\label{eq:subaction-1}
    \phi(x)+v(x)-v(f(x))\le Q \quad \text{ for all } x\in J.
\end{equation}
Since $J$ is completely invariant, $f|_J$ is an open map.
By the proof of Lemma~\ref{lem:branches}, $f|_J$ is distance-expanding with respect to a metric bi-Lipschitz equivalent to the Euclidean metric.
We recall the following consequence of the Ma\~n\'e lemma~\cite[Proposition~3.6 and Lemma~3.15]{LiSu26} (see also~\cite[Theorem~3.1]{Bou11},~\cite[Theorem~6.2]{Je19}).

\begin{lemma}\label{lem:subaction}
There exists a Lipschitz sub-action $v$ for $\phi$.
For each Lyapunov maximizing measure $\mu\in\cM(J,f)$, let $S\=\supp\mu$.
Then $f(S)=S$ and
\begin{equation}\label{eq:subaction-2}
    \phi(x)+v(x)-v(f(x))=Q \quad \text{ for all } x\in S.
\end{equation}
\end{lemma}

For the rest of the article, we fix a Lipschitz sub-action $v$ for $\phi$.

We use the holomorphic analogues $H_{\I}$ of the auxiliary functions introduced by Gao and Shen~\cite[Section~2.1]{GS24} for expanding circle maps.
By Lemma~\ref{lem:branches}, for each $\I\in\Sigma_U$ and $k\in\N$, the branch $g_{\I,k}$ extends to a univalent function on the larger disk $B(z_0,r_0)$, and $f'\circ g_{\I,k}$ is nonvanishing there.
We may therefore choose a holomorphic logarithm $\varphi_{\I,k}$ of $f'\circ g_{\I,k}$ on $B(z_0,r_0)$.
Since any two choices of $\varphi_{\I,k}$ differ by an additive constant in $2\pi i\Z$, the difference $\varphi_{\I,k}(z)-\varphi_{\I,k}(z_0)$ is independent of the choice of branch of the logarithm.
For each $n\in\N$, define the partial sum
\begin{equation}\label{eq:gs-function}
    H_{\I,n}(z)\=\sum_{k=1}^{n}(\varphi_{\I,k}(z)-\varphi_{\I,k}(z_0)).
\end{equation}
Set $H_{\I,0}\=0$ and write
\begin{equation}\label{eq:def-func-1}
    H_{\I}(z)\=\sum_{k=1}^{+\infty}(\varphi_{\I,k}(z)-\varphi_{\I,k}(z_0)).
\end{equation}

\begin{lemma}\label{lem:def-func}
For each $\I\in\Sigma_U$, the series in~\eqref{eq:def-func-1} converges locally uniformly on $B(z_0,r_0)$ to a holomorphic function $H_{\I}$ with $H_{\I}(z_0)=0$.
There exists a constant $C_1>0$, independent of $z_0$ and $\I$, such that
\begin{equation}\label{eq:def-func-2}
    \norm{H_{\I}-H_{\I,n}}_{\CCC^2(U)}\le C_1\rho^n \quad \text{ for all } n\in\N_0.
\end{equation}
Moreover, the map $\I\mapsto H_{\I}$ is continuous with respect to the $\CCC^2(U)$-norm.
\end{lemma}

\begin{proof}
By Lemma~\ref{lem:branches}, $f''/f'$ is bounded on the neighbourhood $V$. Hence, using the estimate~\eqref{eq:branch}, for each $z\in B(z_0,r_0)$ we have
\begin{equation}\label{eq:func-bound}
    \abs{\varphi_{\I,k}'}=\Absbigg{\frac{f''(g_{\I,k})}{f'(g_{\I,k})}g_{\I,k}'}\le C_2\rho^k \quad \text{ and } \quad \abs{\varphi_{\I,k}(z)-\varphi_{\I,k}(z_0)}\le C_2\rho^k\abs{z-z_0},
\end{equation}
where $C_2>0$ is a constant independent of $z_0$, $\I$, and $k$.
By the second inequality in~\eqref{eq:func-bound}, the series in~\eqref{eq:def-func-1} converges locally uniformly on $B(z_0,r_0)$ to a holomorphic function $H_{\I}$.
Since each summand vanishes at $z_0$, we have $H_{\I}(z_0)=0$.
Summing the second inequality of~\eqref{eq:func-bound} over all $k>n$ and applying Cauchy's estimates on the smaller disk $U=B(z_0,r_0/4)$, we obtain $\norm{H_{\I}-H_{\I,n}}_{\CCC^2(U)}\le C_1\rho^n$.

The partial sum $H_{\I,n}$ depends only on the first $n$ inverse branches of $\I$. Hence, if $\I,\,\J\in\Sigma_U$ share their first $n$ inverse branches, then ~\eqref{eq:def-func-2} gives $\norm{H_{\I}-H_{\J}}_{\CCC^2(U)}\le 2C_1\rho^n$.
Hence $\I\mapsto H_{\I}$ is continuous with respect to the $\CCC^2(U)$-norm.
\end{proof}

Since $\RE\varphi_{\I,k}=\log\abs{f'\circ g_{\I,k}}$, for each $z\in B(z_0,r_0)$ we obtain from~\eqref{eq:def-func-1}
\begin{equation*}
    \RE H_{\I}(z)=\sum_{k=1}^{+\infty}\bigl(\log\abs{f'(g_{\I,k}(z))}-\log\abs{f'(g_{\I,k}(z_0))}\bigr).
\end{equation*}
For each $n\in\N$, exponentiating~\eqref{eq:gs-function}, we obtain
\begin{equation}\label{eq:distortion-exponential}
    e^{H_{\I,n}(z)}=\prod_{k=1}^{n}\frac{f'(g_{\I,k}(z))}{f'(g_{\I,k}(z_0))}=\frac{g_{\I,n}'(z_0)}{g_{\I,n}'(z)}.
\end{equation}
Taking logarithmic derivatives in~\eqref{eq:distortion-exponential} gives
\begin{equation*}
    H_{\I,n}'=-\frac{g_{\I,n}''}{g_{\I,n}'}=\sum_{k=1}^{n}\frac{f''(g_{\I,k})}{f'(g_{\I,k})}g_{\I,k}'.
\end{equation*}
By Lemma~\ref{lem:def-func}, let $n\to+\infty$, we obtain
\begin{equation}\label{eq:derivative-series}
    H_{\I}'=\sum_{k=1}^{+\infty}\frac{f''(g_{\I,k})}{f'(g_{\I,k})}g_{\I,k}'.
\end{equation}

\begin{lemma}\label{lem:comparison}
Let $\mu\in\cM(J,f)$ be a Lyapunov maximizing measure with support $S\= \supp\mu$, and let $x\in S\cap U$.
If $\I\in\Sigma_U$ satisfies $g_{\I,n}(x)\in S$ for all $n\in\N$, then
\begin{equation*}
    v(y)-v(x)\ge\RE(H_{\I}(y)-H_{\I}(x)) \quad \text{ for all } y\in J\cap U.
\end{equation*}
\end{lemma}

\begin{proof}
We follow the argument of Gao and Shen~\cite[Lemma~3.5]{GS24} (see also~\cite[Lemma~3.4]{GSZ25}).
Since $J$ is completely invariant, we have $g_{\I,k}(y)\in J$ for all $k\in\N$.
For each $k\in\N$, the sub-action inequality on $J$ and the equality on $S$ yield
\begin{equation*}
    \begin{aligned}
    v(g_{\I,k-1}(y))-v(g_{\I,k}(y))&\ge \log\abs{f'(g_{\I,k}(y))}-Q,\\ v(g_{\I,k-1}(x))-v(g_{\I,k}(x))&= \log\abs{f'(g_{\I,k}(x))}-Q.
    \end{aligned}
\end{equation*}
Summing over $k=1,\,2,\,\ldots,\,n$, we obtain
\begin{equation*}
v(y)-v(x)\ge v(g_{\I,n}(y))-v(g_{\I,n}(x)) +\sum_{k=1}^n\bigl(\log\abs{f'(g_{\I,k}(y))}-\log\abs{f'(g_{\I,k}(x))}\bigr).
\end{equation*}
Since $v$ is Lipschitz continuous and $\abs{g_{\I,n}'}\le C\rho^n$, we have
\begin{equation*}
\abs{v(g_{\I,n}(y))-v(g_{\I,n}(x))}\le \Lip(v)C\rho^n\abs{y-x}\to 0 \quad \text{ as } n\to+\infty.
\end{equation*}
Since $\RE\varphi_{\I,k}=\log\abs{f'\circ g_{\I,k}}$, the sum equals $\RE(H_{\I,n}(y)-H_{\I,n}(x))$ and converges to $\RE(H_{\I}(y)-H_{\I}(x))$.
Letting $n\to+\infty$ yields $v(y)-v(x)\ge\RE(H_{\I}(y)-H_{\I}(x))$.
\end{proof}

\subsection{Local symmetries and transversality}

Proposition~\ref{prop:separation} below is an analogue of Gao and Shen's transversality theorem for expanding circle maps~\cite[Theorem~2.1]{GS24}.
It also strengthens the non-local integrability result of Oh and Winter~\cite[Theorem~3.4]{OW17}.

Let $\widehat{x}\in\hJ$ and put $x\=x_0$. Recall from Lemma~\ref{lem:branches} that for each $n\in\N$, every inverse branch of $f^n$ at $x$ can be extended univalently to $B(x,2r_0)$. Take $U\=B(x,r_0/4)$.
Let $\I\in\Sigma_U$ be the unique sequence of inverse branches such that $\I(x)=\widehat{x}$.
Then $g_{\I,n}(x)=x_{-n}$ for each $n\in\N$.
Since $U$ is centered at $x$, the function $H_{\I}$ in~\eqref{eq:def-func-1} is holomorphic on $B(x,r_0)$ and satisfies $H_{\I}(x)=0$.
For $n\in\N$, put $a_{\I,n}\=g_{\I,n}'(x)$.
For $z\in B(x,r_0)$, define
\begin{equation}\label{sym:chart}
    k_{\widehat{x}}(z)\=\int_x^z e^{-H_{\I}(w)}\,\dd w.
\end{equation}
The integral is taken along any piecewise smooth path in $B(x,r_0)$ from $x$ to $z$ and is independent of the choice of path, since $e^{-H_{\I}}$ is holomorphic on this simply connected disk.

\begin{lemma}\label{lem:coherent-charts}
There exists $r\in(0,r_0)$, depending only on $f$, such that for each $x\in J$ and each backward orbit $\widehat{x}$ of $x$, the map $k_{\widehat{x}}$ is holomorphic and univalent on $B(x,r)$ and satisfies
\begin{equation}\label{sym:chart-derivative}
    \abs{(k_{\widehat{x}})'(z)-1}<1/4 \quad \text{ for all } z\in B(x,r).
\end{equation}
The image $k_{\widehat{x}}(B(x,r))$ contains $B(0,r/2)$.
For each $n\in\N$, we have
\begin{equation}\label{sym:coherence}
    k_{\sigma^n(\widehat{x})}(g_{\I,n}(z)) =a_{\I,n}k_{\widehat{x}}(z)
\end{equation}
on a neighbourhood of $x$.
\end{lemma}

\begin{proof}
By Lemma~\ref{lem:def-func}, we have $\abs{H_{\I}'}\le C_1$ on $U=B(x,r_0/4)$. Choose $r\in(0,r_0/4)$ such that $e^{C_1r}-1<1/4$. Since $H_{\I}(x)=0$, we have $\abs{H_{\I}(z)}\le C_1r$ on $\overline{B(x,r)}$, and~\eqref{sym:chart} gives $\abs{(k_{\widehat{x}})'(z)-1}=\Absbig{e^{-H_{\I}(z)}-1}\le e^{C_1r}-1<1/4$ on $\overline{B(x,r)}$, establishing~\eqref{sym:chart-derivative}. Integrating $(k_{\widehat{x}})'-1$ along the line segment from $w$ to $z$ yields
\begin{equation*}
    \abs{k_{\widehat{x}}(z)-k_{\widehat{x}}(w)-(z-w)}\le\tfrac{1}{4}\abs{z-w} \quad \text{ for all } z,\,w\in\overline{B(x,r)},
\end{equation*}
the univalence of $k_{\widehat{x}}$ on $B(x,r)$ follows immediately. Taking $w=x$ (so that $k_{\widehat{x}}(x)=0$) gives $\abs{k_{\widehat{x}}(z)-(z-x)}\le r/4$ whenever $\abs{z-x}=r$; for every $u\in B(0,r/2)$, we therefore have $\abs{k_{\widehat{x}}(z)-(z-x)}<\abs{(z-x)-u}$ on the circle $\abs{z-x}=r$, so Rouch\'e's theorem implies that $k_{\widehat{x}}-u$ has a zero in $B(x,r)$. Hence $B(0,r/2)\subseteq k_{\widehat{x}}(B(x,r))$.

To prove ~\eqref{sym:coherence}, fix $n\in\N$, write $g\=g_{\I,n}$, and let $\J\in\Sigma_{B(x_{-n},r_0/4)}$ be the sequence of inverse branches associated with $\sigma^n(\widehat{x})$. On a small open disk $D\subseteq B(x,r_0)$ centered at $x$ with $g(D)\subseteq B(x_{-n},r_0)$, by the uniqueness of inverse branches, $g_{\I,n+j}=g_{\J,j}\circ g$ for each $j\in\N$. Since $g(x)=x_{-n}$, splitting the series~\eqref{eq:def-func-1} at the $n$-th term yields
\begin{equation*}
    H_{\I}(z)=H_{\I,n}(z)+H_{\J}(g(z)) \quad \text{ for all } z\in D.
\end{equation*}
By~\eqref{eq:distortion-exponential}, we have $g'=a_{\I,n}e^{-H_{\I,n}}$, using the preceding identity yields
\begin{equation*}
    (k_{\sigma^n(\widehat{x})}\circ g)'(z)=e^{-H_{\J}(g(z))}g'(z)=a_{\I,n}e^{-H_{\I}(z)}=a_{\I,n}(k_{\widehat{x}})'(z) \quad \text{ for all } z\in D.
\end{equation*}
Both $k_{\sigma^n(\widehat{x})}\circ g$ and $a_{\I,n}k_{\widehat{x}}$ vanish at $x$, so they coincide on $D$.
\end{proof}

Let $r$ be the radius from Lemma~\ref{lem:coherent-charts} and set $\eta \= r/8$.
For each $\widehat{x}\in\hJ$, let $\psi_{\widehat{x}}\colon B(0,r/2)\to B(x_0,r)$ denote the inverse of $k_{\widehat{x}}$ on $B(0,r/2)$.
Let $x\in J$, take $U\=B(x,r_0/4)$, and let $\I,\,\J\in\Sigma_U$.
Write $\widehat{x}\=\I(x)$ and $\widehat{y}\=\J(x)$.
For each $n\in\N$ with $\abs{a_{\I,n}}\le\abs{a_{\J,n}}$, define $T_{\I,\J,n}$ near $y_{-n}$ by
\begin{equation}\label{sym:comparison}
    T_{\I,\J,n}(z) \=\psi_{\sigma^n(\widehat{x})} \Bigl(\frac{a_{\I,n}}{a_{\J,n}}k_{\sigma^n(\widehat{y})}(z)\Bigr).
\end{equation}

\begin{proposition}\label{prop:comparison}
If $H_{\I}=H_{\J}$ on $B(x,r_0)$, then each $T_{\I,\J,n}$ extends to a univalent holomorphic map from $B(y_{-n},\eta)$ into $B(x_{-n},r)$ satisfying
\begin{equation}\label{sym:deck-identity}
    T_{\I,\J,n}(y_{-n})=x_{-n} \quad \text{ and } \quad f^n\circ T_{\I,\J,n}=f^n \quad \text{ on } B(y_{-n},\eta).
\end{equation}
Moreover, $T_{\I,\J,n}$ preserves $J$ locally, and $T_{\I,\J,n}^*\mu_f=\mu_f$ on $B(y_{-n},\eta)$.
\end{proposition}
\begin{proof}
Write $T\=T_{\I,\J,n}$. Since $k_{\sigma^n(\widehat{y})}(y_{-n})=0$, integrating~\eqref{sym:chart-derivative} along the line segment from $y_{-n}$ to $z$ yields $\abs{k_{\sigma^n(\widehat{y})}(z)}\le 5\eta/4<r/2$ for all $z\in B(y_{-n},\eta)$. Combined with $0<\abs{a_{\I,n}/a_{\J,n}}\le 1$, definition~\eqref{sym:comparison} therefore produces a univalent holomorphic map $T\colon B(y_{-n},\eta)\to B(x_{-n},r)$ with $T(y_{-n})=x_{-n}$.

By~\eqref{sym:chart}, the equality $H_{\I}=H_{\J}$ implies $k_{\widehat{x}}=k_{\widehat{y}}$, so the relation~\eqref{sym:coherence} in Lemma~\ref{lem:coherent-charts} gives $T\circ g_{\J,n}=g_{\I,n}$ on a neighbourhood of $x$. Consequently, $f^n\circ T=f^n$ on a neighbourhood of $y_{-n}$, and the identity theorem for meromorphic functions extends this equality to $B(y_{-n},\eta)$, establishing~\eqref{sym:deck-identity}. The complete invariance of $J$ then implies that $T$ preserves $J$ locally on $B(y_{-n},\eta)$.
Finally, the identity $f^*\mu_f=d\mu_f$ and~\eqref{sym:deck-identity} give, on $B(y_{-n},\eta)$,
\begin{equation*}
    d^n T^*\mu_f=(f^n\circ T)^*\mu_f=(f^n)^*\mu_f=d^n\mu_f,
\end{equation*}
and hence $T^*\mu_f=\mu_f$.
\end{proof}

\begin{proposition}\label{prop:separation}
Suppose that $f$ is nonexceptional.
Let $x\in J$, take $U\=B(x,r_0/4)$, and let $\I,\,\J\in\Sigma_U$ be distinct.
Then $H_{\I}\not\equiv H_{\J}$ on $B(x,r_0)$ and
\begin{equation*}
    H_{\I}'-H_{\J}'\not\equiv 0 \quad \text{ on } U.
\end{equation*}
\end{proposition}

\begin{proof}
Suppose for a contradiction that $H_{\I}=H_{\J}$ on $B(x,r_0)$, and write $\widehat{x}\=\I(x)$ and $\widehat{y}\=\J(x)$. Since $\I\ne\J$ and each inverse branch on $U$ is uniquely determined by its value at $x$, there exists $q\in\N$ such that $x_{-q}\ne y_{-q}$. Interchanging $\I$ and $\J$ if necessary, we may assume that $\abs{a_{\I,n}}\le\abs{a_{\J,n}}$ holds for infinitely many $n\in\N$. Covering the compact set $J$ by finitely many open disks of radius $\eta/2$ centered at points of $J$, we find one such disk $D$ containing $y_{-n}$ for infinitely many of these indices $n$. For every such $n$, we have $D\subsetneq B(y_{-n},\eta)$, so $T_n\=T_{\I,\J,n}$ restricts to $D$.

By Proposition~\ref{prop:comparison} and Lemma~\ref{lem:symmetry-finite}, the restrictions $T_n|_D$ take only finitely many values. We may therefore select two such indices $m,\,n$ with $n-m\ge q$ satisfying $T_n|_D=T_m|_D$. By~\eqref{sym:deck-identity}, we have $f^m\circ T_m=f^m$ on $D$; since $n-q\ge m$ and $y_{-n}\in D$, it follows that
\begin{equation*}
    x_{-q}=f^{n-q}(T_n(y_{-n}))=f^{n-q}(T_m(y_{-n}))=f^{n-q}(y_{-n})=y_{-q},
\end{equation*}
contradicting our choice of $q$. Thus $H_{\I}\not\equiv H_{\J}$ on $B(x,r_0)$.

Finally, if $H_{\I}'-H_{\J}'\equiv 0$ on $U$, then $H_{\I}-H_{\J}$ is constant on $U$ and vanishes at $x$ because $H_{\I}(x)=H_{\J}(x)=0$; the identity theorem then yields $H_{\I}=H_{\J}$ on $B(x,r_0)$, contrary to what we have shown above.
\end{proof}

\subsection{Separation of derivative values}
Throughout this subsection, let $\mu\in\cM(J,f)$ be an ergodic measure with $h_\mu(f)>0$.

Let $\cP$ be the partition in Proposition~\ref{prop:information}.
Since $\cP$ is generating, $h_\mu(f)$ is the conditional entropy of $X_{-1}$ given $x_0$.
By~\eqref{eq:disintegration}, we obtain
\begin{equation*}
    h_\mu(f)=-\int_J\sum_{j=1}^{\ell}p_j(x)\log p_j(x)\,\dd\mu(x)>0,
\end{equation*}
where $0\log 0\=0$.
Thus there is a set of positive $\mu$-measure on which at least two of the probabilities $p_j(x)$ are positive.

Cover $J$ by finitely many disks of the form $U=B(z_0,r_0/4)$ with $z_0\in J$.
For each such disk $U$, Proposition~\ref{prop:information}~\ref{it:information-branches} implies that two backward orbits of a point $x\in U\cap J$ have the same first label if and only if their first inverse branches agree on $U$.
Hence, for some $U$ in this cover,~\eqref{eq:pair-measure} gives
\begin{equation*}
    \Lambda_U(\{(\I,\J,x):g_{\I,1}\ne g_{\J,1}\})=\int_{U\cap J}\biggl(1-\sum_{j=1}^{\ell}p_j(x)^2\biggr)\,\dd\mu(x)>0.
\end{equation*}
The cylinders of depth one, each determined by the first inverse branch, form a finite partition of $\Sigma_U$.
Hence there exist two distinct cylinders $\cC,\,\cD\subseteq\Sigma_U$ of depth one such that
\begin{equation}\label{eq:positive-pair}
    \Lambda_U(\cC\times\cD\times(U\cap J))>0.
\end{equation}

\begin{proposition}\label{prop:no-collisions}
Let $U\=B(z_0,r_0/4)$ be as in Proposition~\ref{prop:information}~\ref{it:information-branches}.
For each pair of cylinders $\cC,\,\cD\subseteq\Sigma_U$ with distinct first inverse branches,
\begin{equation*}
    \Lambda_U(\{(\I,\J,x)\in\cC\times\cD\times(U\cap J): H_{\I}'(x)=H_{\J}'(x)\})=0.
\end{equation*}
\end{proposition}

\begin{proof}
Fix a compact set $B\subseteq U\cap J$, and write $\cZ_B$ for the set of triples $(\I,\J,x)\in\cC\times\cD\times B$ with $H_{\I}'(x)=H_{\J}'(x)$.
Since $\cC$ and $\cD$ are compact in $\Sigma_U$ and $\I\mapsto H_{\I}'$ is continuous into $\cH(U)$ by Lemma~\ref{lem:def-func}, the family
\begin{equation*}
    \cF\=\{H_{\I}'-H_{\J}':\I\in\cC,\,\J\in\cD\}
\end{equation*}
is compact in $\cH(U)$.
Every pair $(\I,\J)\in\cC\times\cD$ has distinct first inverse branches, so $\I\ne\J$ and Proposition~\ref{prop:separation} gives $0\notin\cF$.
Let $M\in\N$ be given by Lemma~\ref{lem:sublevel} for $B$ and $\cF$, let $s>0$ be the exponent from Proposition~\ref{prop:information}~\ref{it:information-frostman}, and pick $\ve>0$ small enough that $e^{4\ve}\rho^{s/M}<1$.

Now take an arbitrary $\delta>0$, and obtain a compact set $E\subseteq J$ with $\mu(E)>1-\delta$ for which $\mu|_E$ satisfies~\eqref{eq:frostman} by Proposition~\ref{prop:information}~\ref{it:information-frostman}.
For each $n\in\N$, put
\begin{equation*}
    \cZ_n\=\{(\I,\J,x)\in\cZ_B:x\in E \quad \text{ and } \quad \I(x),\,\J(x)\in\cA_n\}.
\end{equation*}
$\cZ_n$ is a Borel set because $(\I,x)\mapsto\I(x)$ and $(\I,x)\mapsto H_{\I}'(x)$ are continuous and $\cA_n$ is a Borel set.
Whenever a word pair $(u,w)$ arises in $\cZ_n$, choose one representative $(\I_*,\J_*,x_*)\in\cZ_n$ with $(w_n(\I_*(x_*)),w_n(\J_*(x_*)))=(u,w)$ and set $F_{u,w}\=H_{\I_*}'-H_{\J_*}'\in\cF$.
For any $(\I,\J,x)\in\cZ_n$ having the same word pair $(u,w)$, Proposition~\ref{prop:information}~\ref{it:information-branches} shows that $\I$ and $\I_*$ share their first $n$ inverse branches, as do $\J$ and $\J_*$.
Thus $H_{\I,n}=H_{\I_*,n}$ and $H_{\J,n}=H_{\J_*,n}$.
Since $H_{\I}'(x)=H_{\J}'(x)$, we obtain
\begin{equation*}
    \abs{F_{u,w}(x)}\le\abs{H_{\I_*}'(x)-H_{\I}'(x)}+\abs{H_{\J_*}'(x)-H_{\J}'(x)}\le 4C_1\rho^n,
\end{equation*}
where each term in the sum is at most $2C_1\rho^n$ by~\eqref{eq:def-func-2}.
Applying Lemma~\ref{lem:pair-estimate} with $\theta\=\rho$ and $C_0\=4C_1$, we obtain a constant $C_\delta>0$ such that
\begin{equation*}
    \Lambda_U(\cZ_n)\le C_\delta\bigl(e^{4\ve}\rho^{s/M}\bigr)^n
\end{equation*}
for all sufficiently large $n$.
By our choice of $\ve$, we have $\Lambda_U(\cZ_n)\to 0$ as $n\to+\infty$.

It remains to estimate $\Lambda_U(\cZ_B\smallsetminus\cZ_n)$.
For each Borel set $A\subseteq\hJ$, it follows from~\eqref{eq:pair-measure} and~\eqref{eq:disintegration} that
\begin{equation*}
    \Lambda_U(\{(\I,\J,x):\I(x)\in A\})=\int_{U\cap J}\hmu_x(A)\,\dd\mu(x)\le\hmu(A).
\end{equation*}
The same bound holds for $\J(x)$, and the base marginal of $\Lambda_U$ is $\mu|_{U\cap J}$. By the definition of $\cZ_n$,
\begin{equation*}
    \Lambda_U(\cZ_B) \le \Lambda_U(\cZ_n)+\mu(J\smallsetminus E)+2(1-\hmu(\cA_n)).
\end{equation*}
By Proposition~\ref{prop:information}~\ref{it:information-words}, $\hmu(\cA_n)\to1$ as $n\to+\infty$. Letting $n\to+\infty$ gives $\Lambda_U(\cZ_B)\le\delta$, and then letting $\delta\downarrow0$ gives $\Lambda_U(\cZ_B)=0$.
An increasing compact exhaustion of $U\cap J$ now yields the desired conclusion.
\end{proof}

\section{Convexity and Covariant Function}\label{sec:geometry}

Let $\mu\in\cM(J,f)$ be an ergodic Lyapunov maximizing measure with $h_\mu(f)>0$, and put $S\=\supp\mu$.
Set $\hS\=\{\widehat{x}\in\hJ:x_{-n}\in S \quad \text{ for all } n\in\N_0\}$, and define $\omega\=f''/f'$ on the neighbourhood $V$ from Lemma~\ref{lem:branches}.
For $\widehat{x}\in\hS$ and $x\in S$, define
\begin{equation*}
    p(\widehat{x})\=\sum_{n=1}^{+\infty}\frac{\omega(x_{-n})}{(f^n)'(x_{-n})} \quad \text{ and } \quad P(x)\=\bigl\{p(\widehat{y}):\widehat{y}\in\hS,\,\pi_0(\widehat{y})=x\bigr\}.
\end{equation*}
Since $\omega$ is bounded on $S$, the series defining $p$ converges uniformly on $\hS$ by~\eqref{eq:expansion}, so $p$ is continuous.
Let $U\=B(z_0,r_0/4)$ with $z_0\in J$.
For each $x\in U\cap S$ and each $\I\in\Sigma_U$ with $\I(x)\in\hS$, the chain rule and~\eqref{eq:derivative-series} give
\begin{equation}\label{eq:slope-derivative}
    p(\I(x))=\sum_{n=1}^{+\infty}\omega(g_{\I,n}(x))g_{\I,n}'(x)=H_{\I}'(x).
\end{equation}
Set $E\=\{x\in S:\diam P(x)>0\}$.

\begin{lemma}\label{lem:slope-sets}
For each $x\in S$, the set $P(x)$ is nonempty and compact.
The graph $\{(x,p)\in S\times\C:p\in P(x)\}$ is compact, and
\begin{equation}\label{eq:slope-prefix}
    \biggl\{\frac{\omega(x)+p}{f'(x)}:p\in P(x)\biggr\}\subseteq P(f(x)) \quad \text{ for all } x\in S.
\end{equation}
The set $E$ is Borel, satisfies $E\subseteq f^{-1}(E)$, and has $\mu(E)=1$.
\end{lemma}

\begin{proof}
Since $f(S)=S$ by Lemma~\ref{lem:subaction}, each $x\in S$ has a backward orbit in $\hS$, so $P(x)\ne\emptyset$.
The set $\hS$ is compact as a closed subset of $\hJ$.
The graph of $P$ is the image of $\hS$ under the continuous map $\widehat{x}\mapsto(\pi_0(\widehat{x}),p(\widehat{x}))$.
Hence the graph of $P$ and each fiber $P(x)$ are compact.
For each $m\in\N$, $\{x\in S:\diam P(x)\ge 1/m\}$ is the projection onto $S$ of the compact set
\begin{equation*}
    \bigl\{(x,p,q)\in S\times\C^2:p,\,q\in P(x),\,\abs{p-q}\ge 1/m\bigr\}.
\end{equation*}
Thus $E$ is a countable union of compact sets and is Borel.

For each $\widehat{x}\in\hS$ with $x_0=x$, the chain rule gives
\begin{equation*}
    p\bigl(\widehat{f}(\widehat{x})\bigr)=\frac{\omega(x)+p(\widehat{x})}{f'(x)}.
\end{equation*}
Since $\widehat{f}\bigl(\hS\bigr)\subseteq\hS$, we obtain~\eqref{eq:slope-prefix} and hence $\diam P(f(x))\ge\diam P(x)/\abs{f'(x)}$.
In particular, $E\subseteq f^{-1}(E)$.

Choose $U$, $\cC$, and $\cD$ as in~\eqref{eq:positive-pair}.
Since all coordinate marginals of $\hmu$ equal $\mu$, we have $\hmu\bigl(\hS\bigr)=1$.
By~\eqref{eq:disintegration} and~\eqref{eq:pair-measure}, both $\I(x)$ and $\J(x)$ belong to $\hS$ for $\Lambda_U$-almost every $(\I,\J,x)$.
It follows from Proposition~\ref{prop:no-collisions} and~\eqref{eq:slope-derivative} that for $\Lambda_U$-almost every $(\I,\J,x)\in\cC\times\cD\times(U\cap J)$,
\begin{equation*}
    p(\I(x))=H_{\I}'(x)\ne H_{\J}'(x)=p(\J(x)).
\end{equation*}
Both values belong to $P(x)$, hence $x\in E$.
Since the $x$-marginal of $\Lambda_U$ is $\mu|_{U\cap J}$, we obtain
\begin{equation*}
    \mu(E)\ge\Lambda_U(\cC\times\cD\times(U\cap J))>0.
\end{equation*}
As $E\subseteq f^{-1}(E)$ and $\mu\bigl(f^{-1}(E)\bigr)=\mu(E)$, ergodicity gives $\mu(E)=1$.
\end{proof}

We identify $\C$ with $\R^2$ and write $\xi\cdot z\=\RE(\xi\oz)$ for the Euclidean inner product.
Let $U\subseteq\R^2$ be an open convex set.
A function $u\colon U\to\R$ is called \emph{semiconvex} if $z\mapsto u(z)+a\abs{z}^2$ is convex on $U$ for some $a\ge 0$.
Following~\cite[Section~23]{Roc97}, we define the \emph{subdifferential} of a convex function $F\colon U\to\R$ at $x\in U$ by
\begin{equation*}
    \partial F(x)\=\bigl\{\xi\in\R^2:F(z)\ge F(x)+\xi\cdot(z-x) \quad \text{ for all } z\in U\bigr\}.
\end{equation*}

Let $R$ be the set of $x\in S$ for which the convex hull of $P(x)$ is a nondegenerate line segment.
For $x\in R$, choose distinct $p,\,q\in P(x)$ and set
\begin{equation}\label{eq:slope-direction-choice}
    \tau(x)\=-\frac{\overline{p-q}}{p-q}.
\end{equation}
Set $\tau(x)\=1$ on $J\smallsetminus R$.

\begin{proposition}\label{prop:slope-direction}
The set $R$ is Borel and $\mu(R)=1$.
The function $\tau\colon J\to\{\zeta\in\C:\abs{\zeta}=1\}$ is independent of the choice of $p,\,q$ on $R$, is Borel measurable, and satisfies
\begin{equation}\label{eq:tangent-cocycle}
    \tau(f(x))=\frac{f'(x)^2}{\abs{f'(x)}^2}\tau(x) \quad \text{ for } \mu\text{-almost every } x\in J.
\end{equation}
\end{proposition}

\begin{proof}
We first construct a semiconvex extension of $v|_S$ to $\C$.
For related results on the semiconvexity of calibrated sub-actions, see~\cite[Theorem~2.3]{Ga23} and~\cite[Proposition~5.3]{GT11}.

Put $r\=r_0/4$ and $a\=\max\{C_1/2,\,(\Lip(v)+C_1)/r\}$.
Fix $x\in S$ and $p\in P(x)$.
Choose $\I\in\Sigma_{B(x,r)}$ such that $\I(x)\in\hS$ and $p(\I(x))=p$.
Then $H_{\I}'(x)=p$ by~\eqref{eq:slope-derivative}.
Since $H_{\I,0}=0$, estimate~\eqref{eq:def-func-2} gives $\abs{p}\le C_1$ and $\abs{H_{\I}''}\le C_1$ on $B(x,r)$.
For $y\in S\cap B(x,r)$, Lemma~\ref{lem:comparison} and Taylor's formula give
\begin{equation*}
    v(y)-v(x)\ge\RE(H_{\I}(y)-H_{\I}(x))\ge\RE(p(y-x))-\frac{C_1}{2}\abs{y-x}^2.
\end{equation*}
For $y\in S\smallsetminus B(x,r)$, the Lipschitz continuity of $v$ gives
\begin{equation*}
    v(y)-v(x)-\RE(p(y-x))\ge-(\Lip(v)+C_1)\abs{y-x}\ge-a\abs{y-x}^2.
\end{equation*}
Since $\RE(p(y-x))=\op\cdot(y-x)$, we obtain
\begin{equation}\label{eq:quadratic-support}
    v(y)+a\abs{y}^2\ge v(x)+a\abs{x}^2+(\op+2ax)\cdot(y-x) \quad \text{ for all } x,\,y\in S \quad \text{ and } \quad p\in P(x).
\end{equation}

For $z\in\C$, set
\begin{equation}\label{eq:slope-envelope}
    F(z)\=\max\bigl\{v(x)+a\abs{x}^2+(\op+2ax)\cdot(z-x):x\in S,\,p\in P(x)\bigr\}.
\end{equation}
By Lemma~\ref{lem:slope-sets}, the graph of $P$ is compact.
Hence the maximum is attained and the slopes of the affine functions in~\eqref{eq:slope-envelope} are uniformly bounded.
Thus $F$ is convex and Lipschitz on $\C$.
For $y\in S$,~\eqref{eq:quadratic-support} gives $F(y)\le v(y)+a\abs{y}^2$, with equality by taking $x=y$ in~\eqref{eq:slope-envelope}.
Hence $z\mapsto F(z)-a\abs{z}^2$ is a semiconvex extension of $v|_S$.
By the definition of the subdifferential, we have
\begin{equation}\label{eq:slope-subgradient}
    \op+2ax\in\partial F(x) \quad \text{ for all } x\in S \quad \text{ and } \quad p\in P(x).
\end{equation}

As observed in~\cite[Remark~2.3]{AAC92}, the set of $x\in\C$ for which $\inter\partial F(x)\ne\emptyset$ is at most countable.
Indeed, if $x\ne y$ and $\xi\in\partial F(x)\cap\partial F(y)$, then
\begin{equation*}
    F(y)\ge F(x)+\xi\cdot(y-x) \quad \text{ and } \quad F(x)\ge F(y)+\xi\cdot(x-y).
\end{equation*}
Hence $\partial F(x)\cap\partial F(y)$ is contained in the line $\xi\cdot(y-x)=F(y)-F(x)$.
The interiors of the subdifferentials are therefore pairwise disjoint, and each nonempty interior contains a point of $\Q^2$.

For each $x\in E$, the compact set $P(x)$ has positive diameter.
If $P(x)$ is contained in a line, its convex hull is a nondegenerate line segment.
Thus for $x\in E\smallsetminus R$, the set $P(x)$ contains three noncollinear points.
By~\eqref{eq:slope-subgradient}, so does $\partial F(x)$, which therefore has nonempty interior by convexity.
Hence $E\smallsetminus R$ is at most countable.
Since $E$ is Borel by Lemma~\ref{lem:slope-sets} and $R\subseteq E$, the set $R$ is Borel.
An ergodic invariant measure with an atom is supported on a periodic orbit, so $h_\mu(f)>0$ implies that $\mu$ is nonatomic.
Consequently, $\mu(R)=\mu(E)=1$.

For $x\in R$, all nonzero differences $p-q$ with $p,\,q\in P(x)$ are real multiples of one another.
Hence~\eqref{eq:slope-direction-choice} is independent of the pair and $\abs{\tau(x)}=1$.
Fix a closed subset $K$ of the unit circle.
For each $m\in\N$, let $T_m$ be the set of $x\in S$ for which some $p,\,q\in P(x)$ satisfy
\begin{equation*}
    \abs{p-q}\ge 1/m \quad \text{ and } \quad -\frac{\overline{p-q}}{p-q}\in K.
\end{equation*}
By Lemma~\ref{lem:slope-sets}, the triples $(x,p,q)$ satisfying these conditions form a compact set, so its projection $T_m$ is compact.
Since $R\cap\tau^{-1}(K)=R\cap\bigcup_{m=1}^{+\infty}T_m$ and $\tau=1$ on $J\smallsetminus R$, the function $\tau$ is Borel measurable.

Finally, for $x\in R\cap f^{-1}(R)$ and distinct $p,\,q\in P(x)$, the two elements of $P(f(x))$ given by~\eqref{eq:slope-prefix} differ by $(p-q)/f'(x)$.
It follows from~\eqref{eq:slope-direction-choice} that
\begin{equation*}
    \tau(f(x))=\frac{f'(x)}{\overline{f'(x)}}\tau(x)=\frac{f'(x)^2}{\abs{f'(x)}^2}\tau(x).
\end{equation*}
Since $\mu\bigl(R\cap f^{-1}(R)\bigr)=1$ by invariance,~\eqref{eq:tangent-cocycle} follows.
\end{proof}

Let $F\colon U\to\R$ be a convex $L$-Lipschitz function on an open convex set $U\subseteq\R^2$.
For a compact set $K_0\subseteq U$ and real numbers $a<b$, set
\begin{equation*}
    C\=\{x\in K_0:\partial F(x)\cap(\R\times\{q\})\ne\emptyset \quad \text{ for each } q\in\{a,\,b\}\}.
\end{equation*}
We show that $C$ is contained in the graph of a Lipschitz function of the first coordinate.
For related results, see~\cite[Theorem~2.2]{KS24}.

\begin{lemma}\label{lem:monotone-slices}
The set $C$ is compact. For all $x=(x_1,x_2)$ and $y=(y_1,y_2)$ in $C$,
\begin{equation}\label{geom:slice-projection}
    \abs{x_2-y_2}\le\frac{2L}{b-a}\abs{x_1-y_1}.
\end{equation}
In particular, the first-coordinate projection $\pi\colon C\to\pi(C)$ is bijective and its inverse has Lipschitz constant at most $\sqrt{1+(2L/(b-a))^2}$.
\end{lemma}

\begin{proof}
Let $z\in U$ and $(u,q)\in\partial F(z)$.
For all sufficiently small $t>0$, we have
\begin{equation*}
    \pm tu\le F(z\pm(t,0))-F(z)\le Lt.
\end{equation*}
Hence $\abs{u}\le L$.
Since $F$ is continuous, the definition of $\partial F$ implies that its graph is closed in $U\times\R^2$.
Thus the set
\begin{equation*}
    \bigl\{(z,u,v)\in K_0\times[-L,L]^2:(u,a),\,(v,b)\in\partial F(z)\bigr\}
\end{equation*}
is compact, and so is its projection $C$ onto the first factor.

Let $x=(x_1,x_2)$ and $y=(y_1,y_2)$ belong to $C$.
We may assume that $x_2\ge y_2$.
Choose $(u,a)\in\partial F(x)$ and $(v,b)\in\partial F(y)$.
By the monotonicity of $\partial F$ (see~\cite[Section~24]{Roc97}), we have
\begin{equation*}
    0\le ((u,a)-(v,b))\cdot(x-y)=(u-v)(x_1-y_1)-(b-a)(x_2-y_2).
\end{equation*}
Since $\abs{u},\,\abs{v}\le L$, we obtain $(b-a)\abs{x_2-y_2}\le 2L\abs{x_1-y_1}$.
It follows from~\eqref{geom:slice-projection} that
\begin{equation*}
    \abs{x-y}^2=\abs{x_1-y_1}^2+\abs{x_2-y_2}^2\le\biggl(1+\frac{4L^2}{(b-a)^2}\biggr)\abs{\pi(x)-\pi(y)}^2.
\end{equation*}
Hence $\pi$ is injective and $\Lip(\pi^{-1})\le\sqrt{1+(2L/(b-a))^2}$.
\end{proof}

\begin{lemma}\label{lem:monotone-holder}
Let $\nu$ be a finite Borel measure on a compact interval $I\subseteq\R$.
Suppose that for some $s>0$ and $C_\nu<+\infty$,
\begin{equation}\label{geom:interval-bound}
    \nu(I\cap I')\le C_\nu\abs{I'}^s \quad \text{ for each bounded interval } I'\subseteq\R,
\end{equation}
where $\abs{I'}$ denotes the length of $I'$.
Let $A,\,B\colon I\to\R$ be bounded nondecreasing functions. For each $\alpha\in(0,\min\{s,\,1\})$ and each $\delta>0$, there exists a compact set $E\subseteq I$ such that $\nu(I\smallsetminus E)<\delta$ and $B-A$ is $\alpha$-H\"older on $E$.
\end{lemma}

\begin{proof}
If $I$ consists of a single point, take $E\=I$.
Otherwise, set $H\=A+B$ on $I$ and extend $H$ to $\R$ by its endpoint values.
Let $\sigma_H$ be the finite Lebesgue--Stieltjes measure associated with the right-continuous function $t\mapsto H(t+)$.
Since $A$ and $B$ are nondecreasing, for all $t,\,u\in I$ with $t<u$ we have
\begin{equation*}
    \abs{(B-A)(u)-(B-A)(t)}\le H(u)-H(t)\le H(u+)-H(t-)=\sigma_H([t,u]).
\end{equation*}

For each $t\in I$, set $U_\alpha(t)\=\int_{\R}\abs{t-v}^{-\alpha}\,\dd\sigma_H(v)$, with the convention $0^{-\alpha}=+\infty$.
We first show that $\int_I U_\alpha\,\dd\nu<+\infty$.
Fix $v\in\R$.
Writing $\abs{t-v}^{-\alpha}=\alpha\int_{\abs{t-v}}^{+\infty}r^{-1-\alpha}\,\dd r$ and applying Tonelli's theorem, we obtain
\begin{align*}
    \int_I\abs{t-v}^{-\alpha}\,\dd\nu(t)
    &=\alpha\int_0^{+\infty}r^{-1-\alpha}\nu(I\cap(v-r,v+r))\,\dd r\\
    &\le\alpha 2^s C_\nu\int_0^1 r^{s-\alpha-1}\,\dd r+\alpha\nu(I)\int_1^{+\infty}r^{-1-\alpha}\,\dd r
    =\frac{\alpha 2^s C_\nu}{s-\alpha}+\nu(I),
\end{align*}
where we used~\eqref{geom:interval-bound} for $0<r<1$ and the bound $\nu(I)$ for $r\ge1$.
Since $\alpha<s$, the upper bound is finite and independent of $v$.
Integrating with respect to the finite measure $\sigma_H$ and applying Tonelli's theorem again, we obtain $\int_I U_\alpha\,\dd\nu<+\infty$.

Choose $M>0$ such that $\int_I U_\alpha\,\dd\nu<M\delta$ and set $E\=\{t\in I:U_\alpha(t)\le M\}$.
By Fatou's lemma, $U_\alpha$ is lower semicontinuous, so $E$ is compact.
Moreover,
\begin{equation*}
    \nu(I\smallsetminus E)\le\frac{1}{M}\int_I U_\alpha\,\dd\nu<\delta.
\end{equation*}
Finally, let $t,\,u\in E$ with $t<u$.
Since $\abs{t-v}\le u-t$ for all $v\in[t,u]$, we have
\begin{equation*}
    \abs{(B-A)(u)-(B-A)(t)}\le\sigma_H([t,u])\le(u-t)^\alpha U_\alpha(t)\le M(u-t)^\alpha.\qedhere
\end{equation*}
\end{proof}

\begin{proposition}\label{prop:slope-holder}
Let $\tau$ be as in Proposition~\ref{prop:slope-direction}, and let $s>0$ be the exponent from Proposition~\ref{prop:information}~\ref{it:information-frostman}.
For each $\alpha\in(0,\min\{s,\,1\})$ and each $\delta>0$, there exist a compact set $K\subseteq J$ and a constant $L_K<+\infty$ such that $\mu(K)>1-\delta$ and
\begin{equation}\label{eq:tangent-holder}
    \abs{\tau(x)-\tau(y)}\le L_K\abs{x-y}^\alpha \quad \text{ for all } x,\,y\in K.
\end{equation}
\end{proposition}

\begin{proof}
Assume that $0<\delta<1$.
Let $F\colon\C\to\R$ be the convex Lipschitz function defined in~\eqref{eq:slope-envelope}.
By~\eqref{eq:slope-subgradient}, $\partial F(x)$ contains at least two distinct points for each $x\in R$.
By Proposition~\ref{prop:slope-direction}, $R$ is Borel and $\mu(R)=1$.
Recall from~\cite[Remark~2.3]{AAC92}, $\partial F(x)$ has nonempty interior for at most countably many $x\in\C$.
Thus $R_0\=\{x\in R:\inter\partial F(x)=\emptyset\}$ is Borel, and $\mu(R_0)=1$ since $\mu$ is nonatomic.
By Proposition~\ref{prop:information}~\ref{it:information-frostman} and the inner regularity of $\mu$, we can choose a compact set $D\subseteq R$ with $\mu(D)>1-\delta/2$ such that $\mu|_D$ satisfies~\eqref{eq:frostman} and $\partial F(x)$ is a nondegenerate line segment for each $x\in D$.

For $(e,e')\in\{(1,i),\,(i,1)\}$ and $a,\,b\in\Q$ with $a<b$, set
\begin{equation*}
    D_{e,e',a,b}\=\{x\in D:\partial F(x)\cap(\R e+qe')\ne\emptyset \quad \text{ for each } q\in\{a,\,b\}\}.
\end{equation*}
Since the projection of a nondegenerate line segment onto at least one coordinate axis is a nondegenerate interval, the sets $D_{e,e',a,b}$ form a countable cover of $D$.
By Lemma~\ref{lem:monotone-slices}, each of these sets is compact.
Taking successive differences of the sets in this cover and using the inner regularity of $\mu$, we obtain finitely many pairwise disjoint nonempty compact sets $D_1,\,D_2,\,\ldots,\,D_m$, each contained in some $D_{e,e',a,b}$, such that
\begin{equation*}
    \mu\biggl(\bigcup_{j=1}^m D_j\biggr)>1-\delta/2.
\end{equation*}

Fix $j\in\{1,\,2,\,\ldots,\,m\}$ and choose $e,\,e',\,a,\,b$ such that $D_j\subseteq D_{e,e',a,b}$.
Set $\pi(x)\=x\cdot e$, $T\=\pi(D_j)$, and $I\=[\min T,\max T]$.
By Lemma~\ref{lem:monotone-slices}, the restriction $\pi|_{D_j}$ is injective and its inverse is $L$-Lipschitz for some $L\ge 1$.
Let $\nu\=\pi_*(\mu|_{D_j})$.
For each bounded interval $I'\subseteq\R$ meeting $T$, we have
\begin{equation*}
    \diam\bigl(D_j\cap\pi^{-1}(I')\bigr)\le L\abs{I'}.
\end{equation*}
Hence~\eqref{eq:frostman} gives
\begin{equation*}
    \nu(I\cap I')\le C_D(2L)^s\abs{I'}^s.
\end{equation*}
Thus $\nu$ satisfies~\eqref{geom:interval-bound}.

For each $x\in D_j$, the line segment $\partial F(x)$ meets each of the lines $\R e+ae'$ and $\R e+be'$ at exactly one point.
Hence we may define $A,\,B\colon T\to\R$ by
\begin{equation*}
    A(\pi(x))e+ae'\in\partial F(x) \quad \text{ and } \quad B(\pi(x))e+be'\in\partial F(x).
\end{equation*}
Both functions are bounded by $\Lip(F)$ in absolute value.
By the monotonicity of $\partial F$, for all $x,\,y\in D_j$ we have
\begin{equation*}
    (A(\pi(x))-A(\pi(y)))(\pi(x)-\pi(y))\ge 0.
\end{equation*}
The same inequality holds for $B$.
Thus $A$ and $B$ are nondecreasing on $T$.
Extend both functions to $I$ by assigning to each component of $I\smallsetminus T$ the value at its left endpoint.

By Lemma~\ref{lem:monotone-holder}, there exists a compact set $E\subseteq I$ with $\nu(I\smallsetminus E)<\delta/(2m)$ such that $B-A$ is $\alpha$-H\"older on $E$ with some constant $M>0$.
Set $K_j\=D_j\cap\pi^{-1}(E)$.
Then $K_j$ is compact and $\mu(D_j\smallsetminus K_j)<\delta/(2m)$.

For $x\in K_j$, set
\begin{equation*}
    w_x\=(B-A)(\pi(x))e+(b-a)e'.
\end{equation*}
Since $w_x$ is the difference of two points of the line segment $\partial F(x)$, it follows from~\eqref{eq:slope-subgradient} that $w_x$ is a nonzero real multiple of $\overline{p-q}$ for any distinct $p,\,q\in P(x)$.
Thus~\eqref{eq:slope-direction-choice} gives
\begin{equation*}
    \tau(x)=-\frac{w_x}{\ow_x}.
\end{equation*}
Since $\abs{w_x}\ge b-a$ and $\pi$ is $1$-Lipschitz, for all $x,\,y\in K_j$ we obtain
\begin{equation*}
    \abs{\tau(x)-\tau(y)}\le\frac{2\abs{w_x-w_y}}{b-a}\le\frac{2M}{b-a}\abs{x-y}^\alpha.
\end{equation*}

Finally, set $K\=\bigcup_{j=1}^m K_j$.
Then $K$ is compact and
\begin{equation*}
    \mu(J\smallsetminus K)\le\mu\biggl(J\smallsetminus\bigcup_{j=1}^m D_j\biggr)+\sum_{j=1}^m\mu(D_j\smallsetminus K_j)<\delta.
\end{equation*}
Since the nonempty sets $K_j$ are pairwise disjoint compact sets and $\abs{\tau}=1$, the function $\tau$ is $\alpha$-H\"older on $K$.
\end{proof}

Define $G\colon J\to\C$ by $G(x)\=e^{2v(x)}\tau(x)$, and set $V_0\=\sup\{\abs{v(x)}:x\in J\}$.

\begin{proposition}\label{prop:G}
The function $G$ is Borel measurable and satisfies
\begin{alignat}{2}
    e^{-2V_0} &\le\abs{G(x)}\le e^{2V_0} && \quad \text{ for all } x\in J,\label{geom:G-bounds}\\
    G(f(x)) &=e^{-2Q}f'(x)^2 G(x) && \quad \text{ for } \mu\text{-almost every } x\in J.\label{geom:G-cocycle}
\end{alignat}
Moreover, there exists $\alpha\in(0,1)$ with the following property.
For each $\delta>0$, there exist a compact set $K_\delta\subseteq J$ and a constant $C_\delta>0$ such that $\mu(K_\delta)>1-\delta$ and
\begin{equation}\label{geom:G-holder}
    \abs{G(x)-G(y)}\le C_\delta\abs{x-y}^\alpha \quad \text{ for all } x,\,y\in K_\delta.
\end{equation}
\end{proposition}

\begin{proof}
Since $v$ is continuous, it follows from Proposition~\ref{prop:slope-direction} that $G=e^{2v}\tau$ is Borel measurable.
As $\abs{\tau}\equiv 1$ on $J$, we have $\abs{G(x)}=e^{2v(x)}$ and hence~\eqref{geom:G-bounds}.
For every $x\in S$,~\eqref{eq:subaction-2} gives $v(f(x))=v(x)-Q+\log\abs{f'(x)}$, so $e^{2v(f(x))}=e^{-2Q}\abs{f'(x)}^2 e^{2v(x)}$.
Combined with~\eqref{eq:tangent-cocycle} and $\mu(S)=1$, we obtain
\begin{equation*}
    \begin{aligned}
        G(f(x))&=e^{2v(f(x))}\tau(f(x))=e^{-2Q}\abs{f'(x)}^2 e^{2v(x)}\frac{f'(x)^2}{\abs{f'(x)}^2}\tau(x)\\
        &=e^{-2Q}f'(x)^2 G(x) \quad \text{ for } \mu\text{-a.e. } x\in J.
    \end{aligned}
\end{equation*}

Now let $s>0$ be the exponent from Proposition~\ref{prop:information}~\ref{it:information-frostman}, and fix $\alpha\=\min\{s,\,1\}/2\in(0,\min\{s,\,1\})$.
Given $\delta>0$, Proposition~\ref{prop:slope-holder} provides a compact set $K_\delta\subseteq J$ with $\mu(K_\delta)>1-\delta$ and a constant $L_{K_\delta}<+\infty$ such that $\abs{\tau(x)-\tau(y)}\le L_{K_\delta}\abs{x-y}^\alpha$ for all $x,\,y\in K_\delta$.
Since the derivative of $t\mapsto e^{2t}$ is at most $2e^{2V_0}$ on $[-V_0,V_0]$ and $\abs{\tau(y)}=1$, for all $x,\,y\in K_\delta$ we obtain
\begin{align*}
    \abs{G(x)-G(y)} 
    &\le e^{2v(x)}\abs{\tau(x)-\tau(y)}+\Absbig{e^{2v(x)}-e^{2v(y)}}\\ 
    &\le e^{2V_0}(L_{K_\delta}\abs{x-y}^\alpha+2\Lip(v)\abs{x-y}).
\end{align*}
Using $\abs{x-y}\le(\diam J)^{1-\alpha}\abs{x-y}^\alpha$, the bound~\eqref{geom:G-holder} follows with
\begin{equation*}
    C_\delta\=e^{2V_0}\bigl(L_{K_\delta}+2\Lip(v)(\diam J)^{1-\alpha}\bigr).\qedhere
\end{equation*}
\end{proof}

\section{Proof of the Main Theorem}\label{sec:main-proof}

\begin{proof}[\textbf{Proof of Theorem~\ref{thm:main}}]
For $f(z)=z^{\pm d}$, the Julia set is the unit circle and $f^\#=d$ on $J(f)$.
Hence every invariant probability measure on $J(f)$ is Lyapunov maximizing.
Since the measure $\mu_f$ has entropy $\log d>0$, the two alternatives are mutually exclusive.
By the invariance under M\"obius conjugacy established in Section~\ref{sec:branches}, it remains to prove~\ref{it:main-zero} for hyperbolic rational maps that are not M\"obius conjugate to $z\mapsto z^{\pm d}$.

Suppose that a Lyapunov maximizing measure has positive entropy.
Almost every ergodic component is maximizing, since the Lyapunov exponents of the components are bounded above by $Q$ and have average $Q$.
By the ergodic decomposition theorem and Jacobs' theorem~\cite[Theorems~5.1.3 and~9.6.2]{VO16}, there exists an ergodic Lyapunov maximizing measure $\mu$ with $h_\mu(f)>0$.

Choose $U$, $\cC$, and $\cD$ as in~\eqref{eq:positive-pair}.
By inner regularity, there exists a compact set $B\subseteq U\cap J$ such that
\begin{equation*}
    b\=\Lambda_U(\cC\times\cD\times B)>0.
\end{equation*}
By Proposition~\ref{prop:G}, Proposition~\ref{prop:information}~\ref{it:information-frostman}, and the inner regularity of $\mu$, we may choose a compact set $K\subseteq J$ with $\mu(J\smallsetminus K)<b/4$ such that $G|_K$ is $\alpha$-H\"older and $\mu|_K$ satisfies~\eqref{eq:frostman} with exponent $s>0$.
By the $f$-invariance of $\mu$, we may further assume that~\eqref{geom:G-cocycle} holds at $f^k(x)$ for all $x\in K$ and $k\in\N_0$.

By Lemma~\ref{lem:def-func} and the compactness of $\cC$, $\cD$, and $B$, the family
\begin{equation*}
    \cF\=\bigl\{e^{2(H_{\I}-H_{\I}(t))}-e^{2(H_{\J}-H_{\J}(t))}:\I\in\cC,\,\J\in\cD,\,t\in B\bigr\}
\end{equation*}
is compact in $\cH(U)$.
If the two exponential functions were identical on $U$, taking logarithmic derivatives would give $H_{\I}'\equiv H_{\J}'$ on $U$.
This contradicts Proposition~\ref{prop:separation} since $\I$ and $\J$ have distinct first inverse branches.
Hence $0\notin\cF$.

Let $M\in\N$ be given by Lemma~\ref{lem:sublevel} for $B$ and $\cF$.
Set $\theta\=\rho^\alpha$ and choose $\ve>0$ such that $e^{4\ve}\theta^{s/M}<1$.
For each $n\in\N$, let $\cD_n$ be the Borel set of all $(\I,\J,x)\in\cC\times\cD\times(B\cap K)$ such that
\begin{equation*}
    \I(x),\,\J(x)\in\cA_n \quad \text{ and } \quad g_{\I,n}(x),\,g_{\J,n}(x)\in K.
\end{equation*}
By~\eqref{eq:pair-measure} and~\eqref{eq:disintegration}, the images of $\Lambda_U$ under the maps $(\I,\J,x)\mapsto\I(x)$ and $(\I,\J,x)\mapsto\J(x)$ are both bounded above by $\hmu$.
Since all coordinate marginals of $\hmu$ equal $\mu$, we obtain
\begin{equation*}
    \Lambda_U(\cD_n)\ge b-3\mu(J\smallsetminus K)-2(1-\hmu(\cA_n)).
\end{equation*}
By Proposition~\ref{prop:information}~\ref{it:information-words},
\begin{equation}\label{eq:main-lower}
    \liminf_{n\to+\infty}\Lambda_U(\cD_n)\ge b-3\mu(J\smallsetminus K)>0.
\end{equation}

Fix $n\in\N$.
For each word pair $(u,w)$ occurring in $\cD_n$, choose $(\I_*,\J_*,t)\in\cD_n$ such that
\begin{equation*}
    w_n(\I_*(t))=u \quad \text{ and } \quad w_n(\J_*(t))=w,
\end{equation*}
and set
\begin{equation*}
    F_{u,w}\=e^{2(H_{\I_*}-H_{\I_*}(t))}-e^{2(H_{\J_*}-H_{\J_*}(t))}\in\cF.
\end{equation*}
Let $(\I,\J,x)\in\cD_n$ have the same word pair.
By Proposition~\ref{prop:information}~\ref{it:information-branches}, we have
\begin{equation*}
    g_{\I,n}=g_{\I_*,n} \quad \text{ and } \quad g_{\J,n}=g_{\J_*,n} \quad \text{ on } U.
\end{equation*}
Write $g\=g_{\I_*,n}$.
Since $g(x),\,g(t)\in K$, applying~\eqref{geom:G-cocycle} along their forward orbits gives
\begin{equation*}
    G(z)g'(z)^2=e^{-2nQ}G(g(z)) \quad \text{ for all } z\in\{x,\,t\}.
\end{equation*}
Together with~\eqref{eq:distortion-exponential}, we obtain
\begin{equation*}
    \frac{G(x)}{G(t)}
    =\biggl(\frac{g'(t)}{g'(x)}\biggr)^2\frac{G(g(x))}{G(g(t))}
    =e^{2(H_{\I_*,n}(x)-H_{\I_*,n}(t))}\frac{G(g(x))}{G(g(t))}.
\end{equation*}
Let $L_K$ be an $\alpha$-H\"older constant for $G$ on $K$.
By~\eqref{geom:G-bounds} and~\eqref{eq:branch},
\begin{equation*}
    \Absbigg{\frac{G(g(x))}{G(g(t))}-1}
    \le e^{2V_0}L_K\abs{g(x)-g(t)}^\alpha
    \le e^{2V_0}L_K(C\diam B)^\alpha\rho^{\alpha n}.
\end{equation*}
By~\eqref{eq:def-func-2}, the functions $H_{\I_*,n}$ and $H_{\I_*}$ are uniformly bounded on $U$ and $\norm{H_{\I_*,n}-H_{\I_*}}_{\CCC^2(U)}\le C_1\rho^n$.
Since the exponential function is Lipschitz on bounded disks and $\rho<\theta$, there exists a constant $C'>0$, independent of $n$ and $(u,w)$, such that
\begin{equation}\label{eq:main-word}
    \Absbigg{\frac{G(x)}{G(t)}-e^{2(H_{\I_*}(x)-H_{\I_*}(t))}}\le C'\theta^n.
\end{equation}
The same estimate holds with $\J_*$ in place of $\I_*$.
Hence
\begin{equation*}
    \abs{F_{u,w}(x)}\le 2C'\theta^n.
\end{equation*}

Applying Lemma~\ref{lem:pair-estimate} with $E=K$ and $C_0=2C'$, we obtain a constant $C''>0$ such that
\begin{equation*}
    \Lambda_U(\cD_n)\le C''\bigl(e^{4\ve}\theta^{s/M}\bigr)^n
\end{equation*}
for all sufficiently large $n\in\N$.
Since $e^{4\ve}\theta^{s/M}<1$, we have $\Lambda_U(\cD_n)\to0$ as $n\to+\infty$, contradicting~\eqref{eq:main-lower}.
\end{proof}

\begin{rem}\label{rem:harmonic}
The zero entropy conclusion of Theorem~\ref{thm:main} need not hold for harmonic potentials that are not cohomologous to a constant.
For example, let $f(z)\=z^2-3$.
Its Julia set is a real Cantor set, and coding orbits by the signs of successive iterates conjugates $f|_{J(f)}$ to the one-sided full shift on two symbols.
Since $f(\sqrt{3})=0$ and $0$ escapes to $\infty$, the slit plane $\C\smallsetminus\{\sqrt{3}-it:t\ge 0\}$ is a simply connected neighbourhood of $J(f)$.
The branch $A(z)\=\arg(z-\sqrt{3})$ with values in $(-\pi/2,3\pi/2)$ is harmonic on this domain.
For $x\in J(f)$, we have $A(x)=0$ if both $x$ and $f(x)$ are positive, and $A(x)=\pi$ otherwise.
Thus the measure of maximal entropy on the subshift forbidding two consecutive positive signs corresponds to a maximizing measure for $A$ of entropy $\log\bigl((1+\sqrt{5})/2\bigr)>0$.
Since $A$ takes different values at the two fixed points of $f$ in $J(f)$, it is not cohomologous to a constant on $J(f)$.
\end{rem}

\begin{rem}\label{rem:pressure}
Let $P(t)$ denote the topological pressure of the potential $t\ell_f$ with respect to $f|_{J(f)}$, that is,
\begin{equation*}
    P(t)=P_{\mathrm{top}}(f|_{J(f)},t\ell_f), \quad t\in\R.
\end{equation*}
Theorem~\ref{thm:main} implies the following dichotomy:
\begin{equation*}
    \lim_{t\to+\infty}(P(t)-tQ)=
    \begin{cases}
        \log d & \text{ in case~\ref{it:main-power},}\\
        0 & \text{ in case~\ref{it:main-zero}.}
    \end{cases}
\end{equation*}
Indeed, in the first case every invariant measure is Lyapunov maximizing, so $P(t)=tQ+\log d$.
In the second case, for each $t>0$, let $\mu_t$ be an equilibrium measure for $t\ell_f$.
By the variational principle, we have
\begin{equation*}
    0\le Q-\chi_{\mu_t}(f)\le\frac{h_{\mu_t}(f)}{t}\le\frac{\log d}{t}.
\end{equation*}
Thus every weak$^\ast$ accumulation point of $\mu_t$ as $t\to+\infty$ is Lyapunov maximizing and hence has zero entropy.
Since entropy is upper semicontinuous, we obtain $h_{\mu_t}(f)\to0$.
Consequently, we have
\begin{equation*}
    0\le P(t)-tQ\le h_{\mu_t}(f)\to0.
\end{equation*}
\end{rem}


\begin{thebibliography}{9999999999}

\bibitem[AAC92]{AAC92}
\textsc{Alberti,~G.}, \textsc{Ambrosio,~L.}, and \textsc{Cannarsa,~P.},
On the singularities of convex functions.
\textit{Manuscripta Math.} {\bf 76} (1992), 421--435.

%\bibitem[AC88]{AC88}
%\textsc{Algoet,~P.H.} and \textsc{Cover,~T.M.},
%A sandwich proof of the Shannon--McMillan--Breiman theorem.
%\textit{Ann.\ Probab.} {\bf 16} (1988), 899--909.

%\bibitem[BP14]{BP14}
%\textsc{Balka,~R.} and \textsc{Peres,~Y.},
%Restrictions of Brownian motion.
%\textit{C.\ R.\ Math.\ Acad.\ Sci.\ Paris} {\bf 352} (2014), 1057--1061.

%\bibitem[BE14]{BE14}
%\textsc{Barrett,~M.} and \textsc{Eremenko,~A.},
%On the spherical derivative of a rational function.
%\textit{Anal.\ Math.\ Phys.} {\bf 4} (2014), 73--81.

\bibitem[Boc18]{Boc18}
\textsc{Bochi,~J.},
Ergodic optimization of Birkhoff averages and Lyapunov exponents.
In \textit{Proc.\ Internat.\ Congr.\ Math.\ (Rio de Janeiro 2018)}, Volume~III,
World Sci.\ Publ., Singapore, 2018, pp.~1825--1846.

\bibitem[Bou00]{Bou00}
\textsc{Bousch,~T.},
Le poisson n'a pas d'ar\^{e}tes.
\textit{Ann.\ Inst.\ Henri Poincar\'{e} Probab.\ Stat.} {\bf 36} (2000), 489--508.

\bibitem[Bou01]{Bou01}
\textsc{Bousch,~T.},
La condition de Walters.
\textit{Ann.\ Sci.\ \'Ec.\ Norm.\ Sup\'er.\ (4)} {\bf 34} (2001), 287--311.

\bibitem[Bou08]{Bou08}
\textsc{Bousch,~T.},
Nouvelle preuve d'un th\'eor\`eme de Yuan et Hunt.
\textit{Bull.\ Soc.\ Math.\ France} {\bf 136} (2008), 227--242.

\bibitem[Bou11]{Bou11}
\textsc{Bousch,~T.},
Le lemme de Ma\~n\'e-Conze-Guivarc'h pour les syst\`emes amphidynamiques rectifiables.
\textit{Ann.\ Fac.\ Sci.\ Toulouse Math.\ (6)} {\bf 20} (2011), 1--14.

%\bibitem[Bre57]{Bre57}
%\textsc{Breiman,~L.},
%The individual ergodic theorem of information theory.
%\textit{Ann.\ Math.\ Statist.} {\bf 28} (1957), 809--811.

\bibitem[Br08]{Br08}
\textsc{Br\'emont,~J.},
Entropy and maximizing measures of generic continuous functions.
\textit{C.\ R.\ Math.\ Acad.\ Sci.\ Paris} {\bf 346} (2008), 199--201.

\bibitem[BQ07]{BQ07}
\textsc{Bressaud,~X.} and \textsc{Quas,~A.},
Rate of approximation of minimizing measures.
\textit{Nonlinearity} {\bf 20} (2007), 845--853.

\bibitem[Br65]{Br65}
\textsc{Brolin,~H.},
Invariant sets under iteration of rational functions.
\textit{Ark.\ Mat.} {\bf 6} (1965), 103--144.

\bibitem[Car28]{Car28}
\textsc{Cartan,~H.},
Sur les syst\`emes de fonctions holomorphes \`a vari\'et\'es lin\'eaires lacunaires et leurs applications.
\textit{Ann.\ Sci.\ \'Ec.\ Norm.\ Sup\'er.\ (3)} {\bf 45} (1928), 255--346.

\bibitem[Co16]{Co16}
\textsc{Contreras,~G.},
Ground states are generically a periodic orbit.
\textit{Invent.\ Math.} {\bf 205} (2016), 383--412.

\bibitem[CLT01]{CLT01}
\textsc{Contreras,~G.}, \textsc{Lopes,~A.O.}, and \textsc{Thieullen,~Ph.},
Lyapunov minimizing measures for expanding maps of the circle.
\textit{Ergodic Theory Dynam.\ Systems} {\bf 21} (2001), 1379--1409.

\bibitem[CFS82]{CFS82}
\textsc{Cornfeld,~I.P.}, \textsc{Fomin,~S.V.}, and \textsc{Sinai,~Ya.G.},
\textit{Ergodic Theory},
volume~245 of \textit{Grundlehren Math.\ Wiss.},
Springer, New York, 1982.

\bibitem[DFG23]{DFG23}
\textsc{Dujardin,~R.}, \textsc{Favre,~C.}, and \textsc{Gauthier,~T.},
When do two rational functions have locally biholomorphic Julia sets?
\textit{Trans.\ Amer.\ Math.\ Soc.} {\bf 376} (2023), 1601--1624.

\bibitem[FLM83]{FLM83}
\textsc{Freire,~A.}, \textsc{Lopes,~A.}, and \textsc{Ma\~n\'e,~R.},
An invariant measure for rational maps.
\textit{Bol.\ Soc.\ Brasil.\ Mat.} {\bf 14} (1983), 45--62.

\bibitem[Ga23]{Ga23}
\textsc{Gao},~Rui,
Regularity of calibrated sub-actions for circle expanding maps and Sturmian optimization.
\textit{Ergodic Theory Dynam.\ Systems} {\bf 43} (2023), 1909--1921.

\bibitem[GS24]{GS24}
\textsc{Gao},~Rui and \textsc{Shen},~Weixiao,
Low complexity of optimizing measures over an expanding circle map.
\textit{Comm.\ Math.\ Phys.} {\bf 405} (2024), article no.~246.

\bibitem[GSZ25]{GSZ25}
\textsc{Gao},~Rui, \textsc{Shen},~Weixiao, and \textsc{Zhang},~Ruiqin,
Typicality of periodic optimization over an expanding circle map.
Preprint, (arXiv:2501.10949v3), 2026.

\bibitem[GT11]{GT11}
\textsc{Garibaldi,~E.} and \textsc{Thieullen,~Ph.},
Minimizing orbits in the discrete Aubry--Mather model.
\textit{Nonlinearity} {\bf 24} (2011), 563--611.

\bibitem[HLMXZ25]{HLMXZ25}
\textsc{Huang},~Wen, \textsc{Lian},~Zeng, \textsc{Ma},~Xiao, \textsc{Xu},~Leiye, and \textsc{Zhang},~Yiwei,
Ergodic optimization theory for a class of typical maps.
\textit{J.\ Eur.\ Math.\ Soc.} (2025), published online first, doi:10.4171/JEMS/1652.

\bibitem[HXY25]{HXY25}
\textsc{Huang},~Wen, \textsc{Xu},~Leiye, and \textsc{Yang},~Dawei,
Lyapunov optimizing measures and periodic measures for $C^2$ expanding maps.
\textit{Acta Math.\ Sin.\ (Engl.\ Ser.)} {\bf 41} (2025), 2259--2274.

\bibitem[HO96a]{HO96a}
\textsc{Hunt,~B.R.} and \textsc{Ott,~E.},
Optimal periodic orbits of chaotic systems.
\textit{Phys.\ Rev.\ Lett.} {\bf 76} (1996), 2254--2257.

\bibitem[HO96b]{HO96b}
\textsc{Hunt,~B.R.} and \textsc{Ott,~E.},
Optimal periodic orbits of chaotic systems occur at low period.
\textit{Phys.\ Rev.\ E} {\bf 54} (1996), 328--337.

\bibitem[Je96]{Je96}
\textsc{Jenkinson,~O.},
\textit{Conjugacy Rigidity, Cohomological Triviality and Barycentres of Invariant Measures}.
Ph.D.~Thesis, University of Warwick, 1996.

\bibitem[Je00]{Je00}
\textsc{Jenkinson,~O.},
Frequency locking on the boundary of the barycentre set.
\textit{Exp.\ Math.} {\bf 9} (2000), 309--317.

\bibitem[Je06]{Je06}
\textsc{Jenkinson,~O.},
Ergodic optimization.
\textit{Discrete Contin.\ Dyn.\ Syst.} {\bf 15} (2006), 197--224.

\bibitem[Je07]{Je07}
\textsc{Jenkinson,~O.},
Optimization and majorization of invariant measures.
\textit{Electron.\ Res.\ Announc.\ Amer.\ Math.\ Soc.} {\bf 13} (2007), 1--12.

\bibitem[Je08]{Je08}
\textsc{Jenkinson,~O.},
A partial order on $\times 2$-invariant measures.
\textit{Math.\ Res.\ Lett.} {\bf 15} (2008), 893--900.

\bibitem[Je19]{Je19}
\textsc{Jenkinson,~O.},
Ergodic optimization in dynamical systems.
\textit{Ergodic Theory Dynam.\ Systems} {\bf 39} (2019), 2593--2618.

\bibitem[JM08]{JM08}
\textsc{Jenkinson,~O.} and \textsc{Morris,~I.D.},
Lyapunov optimizing measures for $C^1$ expanding maps of the circle.
\textit{Ergodic Theory Dynam.\ Systems} {\bf 28} (2008), 1849--1860.

\bibitem[JX25]{JX25}
\textsc{Ji},~Zhuchao and \textsc{Xie},~Junyi,
Local rigidity of Julia sets.
To appear in \textit{Amer.\ J.\ Math.}

\bibitem[KS24]{KS24}
\textsc{Kramkov,~D.} and \textsc{S\^{\i}rbu,~M.},
Singularities of Fitzpatrick and convex functions.
\textit{J.\ Convex Anal.} {\bf 31} (2024), 827--846.

\bibitem[Lev90]{Lev90}
\textsc{Levin,~G.M.},
Symmetries on the Julia set.
\textit{Math.\ Notes} {\bf 48} (1990), 1126--1131.

%\bibitem[LP97]{LP97}
%\textsc{Levin,~G.} and \textsc{Przytycki,~F.},
%When do two rational functions have the same Julia set?
%\textit{Proc.\ Amer.\ Math.\ Soc.} {\bf 125} (1997), 2179--2190.

\bibitem[LiSu26]{LiSu26}
\textsc{Li},~Zhiqiang and \textsc{Sun},~Yiqing,
Tropical thermodynamic formalism.
\textit{Adv.\ Math.} {\bf 491} (2026), 110864.

\bibitem[LZ25]{LZ25}
\textsc{Li},~Zhiqiang and \textsc{Zhang},~Yiwei,
Ground states and periodic orbits for expanding Thurston maps.
\textit{Math.\ Ann.} {\bf 391} (2025), 3913--3985.

\bibitem[Ly83]{Ly83}
\textsc{Lyubich,~M.Yu.},
Entropy properties of rational endomorphisms of the Riemann sphere.
\textit{Ergodic Theory Dynam.\ Systems} {\bf 3} (1983), 351--385.

%\bibitem[LM97]{LM97}
%\textsc{Lyubich,~M.} and \textsc{Minsky,~Y.},
%Laminations in holomorphic dynamics.
%\textit{J.\ Differential Geom.} {\bf 47} (1997), 17--94.

\bibitem[Ma83]{Ma83}
\textsc{Ma\~n\'e,~R.},
On the uniqueness of the maximizing measure for rational maps.
\textit{Bol.\ Soc.\ Brasil.\ Mat.} {\bf 14} (1983), 27--43.

\bibitem[Ma88]{Ma88}
\textsc{Ma\~n\'e,~R.},
The Hausdorff dimension of invariant probabilities of rational maps.
In \textit{Dynamical Systems, Valparaiso 1986},
volume~1331 of \textit{Lecture Notes in Math.},
Springer, Berlin, 1988, pp.~86--117.

\bibitem[Mil06]{Mil06}
\textsc{Milnor,~J.},
\textit{Dynamics in One Complex Variable}, 3rd ed.,
volume~160 of \textit{Ann.\ of Math.\ Stud.},
Princeton Univ.\ Press, Princeton, NJ, 2006.

\bibitem[MT13]{MT13}
\textsc{Morita,~T.} and \textsc{Tokunaga,~Y.},
Measures with maximum total exponent and generic properties of $C^1$ expanding maps.
\textit{Hiroshima Math.\ J.} {\bf 43} (2013), 351--370.

\bibitem[Mo08]{Mo08}
\textsc{Morris,~I.D.},
Maximizing measures of generic H\"older functions have zero entropy.
\textit{Nonlinearity} {\bf 21} (2008), 993--1000.

\bibitem[Mo10]{Mo10}
\textsc{Morris,~I.D.},
Ergodic optimization for generic continuous functions.
\textit{Discrete Contin.\ Dyn.\ Syst.} {\bf 27} (2010), 383--388.

\bibitem[MSV20]{MSV20}
\textsc{Morro,~M.}, \textsc{Sant'Anna,~R.}, and \textsc{Varandas,~P.},
Ergodic optimization for hyperbolic flows and Lorenz attractors.
\textit{Ann.\ Henri Poincar\'e} {\bf 21} (2020), 3253--3283.

\bibitem[OW17]{OW17}
\textsc{Oh,~H.} and \textsc{Winter,~D.},
Prime number theorems and holonomies for hyperbolic rational maps.
\textit{Invent.\ Math.} {\bf 208} (2017), 401--440.

\bibitem[PU10]{PU10}
\textsc{Przytycki,~F.} and \textsc{Urba\'nski,~M.},
\textit{Conformal Fractals: Ergodic Theory Methods},
Cambridge Univ.\ Press, Cambridge, 2010.

\bibitem[QS12]{QS12}
\textsc{Quas,~A.} and \textsc{Siefken,~J.},
Ergodic optimization of super-continuous functions on shift spaces.
\textit{Ergodic Theory Dynam.\ Systems} {\bf 32} (2012), 2071--2082.

\bibitem[Roc97]{Roc97}
\textsc{Rockafellar,~R.T.},
\textit{Convex Analysis}, reprint of the 1970 original,
Princeton Univ.\ Press, Princeton, NJ, 1997.

\bibitem[Rok49]{Rok49}
\textsc{Rokhlin,~V.A.},
Selected topics from the metric theory of dynamical systems.
\textit{Uspekhi Mat.\ Nauk} {\bf 4} (1949), 57--128.

\bibitem[ST20]{ST20}
\textsc{Shinoda,~M.} and \textsc{Takahasi,~H.},
Lyapunov optimization for non-generic one-dimensional expanding Markov maps.
\textit{Ergodic Theory Dynam.\ Systems} {\bf 40} (2020), 2571--2592.

\bibitem[STY26]{STY26}
\textsc{Shinoda,~M.}, \textsc{Takahasi,~H.}, and \textsc{Yamamoto,~K.},
Ergodic optimization for continuous functions on non-Markov shifts.
\textit{Ergodic Theory Dynam.\ Systems} {\bf 46} (2026), 263--290.

\bibitem[VO16]{VO16}
\textsc{Viana,~M.} and \textsc{Oliveira,~K.},
\textit{Foundations of Ergodic Theory},
volume~151 of \textit{Cambridge Stud.\ Adv.\ Math.},
Cambridge Univ.\ Press, Cambridge, 2016.

%\bibitem[Wal75a]{Wal75a}
%\textsc{Walters,~P.},
%A variational principle for the pressure of continuous transformations.
%\textit{Amer.\ J.\ Math.} {\bf 97} (1975), 937--971.

%\bibitem[Wal75b]{Wal75b}
%\textsc{Walters,~P.},
%\textit{Ergodic Theory---Introductory Lectures},
%volume~458 of \textit{Lecture Notes in Math.},
%Springer, Berlin, 1975.

\bibitem[YZ22]{YZ22}
\textsc{Yang},~Dawei and \textsc{Zhang},~Jinhua,
Ergodic optimization for some dynamical systems beyond uniform hyperbolicity.
\textit{Dyn.\ Syst.} {\bf 37} (2022), 630--647.

\bibitem[YH99]{YH99}
\textsc{Yuan},~Guocheng and \textsc{Hunt,~B.R.},
Optimal orbits of hyperbolic systems.
\textit{Nonlinearity} {\bf 12} (1999), 1207--1224.

\bibitem[Zd90]{Zd90}
\textsc{Zdunik,~A.},
Parabolic orbifolds and the dimension of the maximal measure for rational maps.
\textit{Invent.\ Math.} {\bf 99} (1990), 627--649.

\bibitem[Zd14]{Zd14}
\textsc{Zdunik,~A.},
Characteristic exponents of rational functions.
\textit{Bull.\ Pol.\ Acad.\ Sci.\ Math.} {\bf 62} (2014), 257--263.

\bibitem[Zer04]{Zer04}
\textsc{Zeriahi,~A.},
The size of plurisubharmonic lemniscates in terms of Hausdorff--Riesz measures and capacities.
\textit{Proc.\ Lond.\ Math.\ Soc.\ (3)} {\bf 89} (2004), 104--122.

\end{thebibliography}
\end{document}